\documentclass[preprint,3p,times]{elsarticle}
\usepackage[T1]{fontenc}
\usepackage{lineno}
\usepackage{amsmath,amssymb,amsthm,bm,booktabs,array}
\usepackage{algorithm}
\usepackage{algpseudocode}
\algrenewcommand{\algorithmicrequire}{\textbf{Input:}}
\algrenewcommand{\algorithmicensure}{\textbf{Output:}}
\usepackage[colorlinks=true,linkcolor=blue,citecolor=blue,urlcolor=blue]{hyperref}
\usepackage{xurl}
\usepackage{microtype}
\usepackage{graphicx}
\usepackage{flafter}
\usepackage{placeins}
\usepackage{enumitem}
\newlist{modelconditions}{enumerate}{1}
\setlist[modelconditions]{label=(\roman*),leftmargin=2.3em,
  itemsep=0.35\baselineskip,topsep=0.4\baselineskip,parsep=0pt}
\journal{Journal of Computational Physics}
\newcommand{\R}{\mathbb R}
\newcommand{\X}{\boldsymbol X}
\newcommand{\Y}{\boldsymbol Y}
\newcommand{\nvec}{\boldsymbol n}
\newcommand{\Nvec}{\boldsymbol N}
\newcommand{\evec}{\boldsymbol e_3}
\newcommand{\cGamma}{\boldsymbol c_\Gamma}
\newcommand{\nGamma}{\boldsymbol n_\Gamma}
\newcommand{\dt}{\,\mathrm d}
\newcommand{\Id}{\operatorname{id}}

\newcommand{\mgrad}{\nabla_{S^m}}
\newtheorem{theorem}{Theorem}[section]
\newtheorem{lemma}[theorem]{Lemma}

\theoremstyle{definition}
\newtheorem{definition}[theorem]{Definition}
\theoremstyle{remark}
\newtheorem{remark}[theorem]{Remark}
\numberwithin{equation}{section}
\begin{document}
\begin{frontmatter}
\title{Arbitrarily high-order structure-preserving parametric finite element methods for solid-state dewetting in three dimensions}
\author{Dongmin Wang}
\ead{e1583440@u.nus.edu}
\affiliation{organization={Department of Mathematics, National University of Singapore},
  cyp={\space}, country={Singapore}, postcodesep={}, postcode={119076}}
\begin{abstract}
We develop arbitrarily high-order structure-preserving parametric finite
element methods for three-dimensional isotropic solid-state dewetting (SSD)
on a flat substrate. Using the conformal local pullback framework
(Bao et al, 2026),
we reformulate the sharp-interface model of SSD on a fixed reference surface.
For smooth interfaces of disk topology, we prove that the pullback system
enforces conformality and leads to the original sharp-interface model. Isoparametric finite elements and
Runge--Kutta collocation methods are used in discretization. With averaged surface and
boundary normal--Jacobian vectors, the scheme conserves film volume and dissipates
interfacial energy for algebraically stable methods. We also develop a robust, energy-stable
predictor--corrector scheme with finitely many Picard steps as
predictors, followed by one linear corrector. Its linear systems are
well--posed under stated conditions, although exact volume conservation
is generally lost.
Numerical tests with Gauss--Legendre and Radau IIA methods show the
expected orders and evolutions.
\end{abstract}
\end{frontmatter}

\section{Introduction}\label{sec:introduction}
During annealing at temperatures well below its melting point, a thin
 solid film can retract and expose the underlying substrate. This process, known as
solid-state dewetting (SSD), is driven by a reduction in total
interfacial energy and can occur through hole growth or edge
retraction~\cite{SrolovitzSafran1986a,SrolovitzSafran1986b,Thompson2012}.
In microelectronic devices, gaps formed by dewetting can interrupt
electrical conduction through thin metal layers~\cite{Thompson2012}.
Patterning the film or substrate can guide
dewetting to produce ordered arrays of metal particles with controlled
size and spacing~\cite{GiermannThompson2005,KimGiermannThompson2009,YeThompson2010}.
Such arrays can be used for plasmonic sensing~\cite{ChenEtAl2024}
and as catalysts for nanowire growth~\cite{SchvartzmanEtAl2013}.

\begin{figure}[htbp]
 \centering
 \setlength{\abovecaptionskip}{4pt}
 \includegraphics[width=0.9\textwidth,trim=0 5.5bp 0 0,clip]{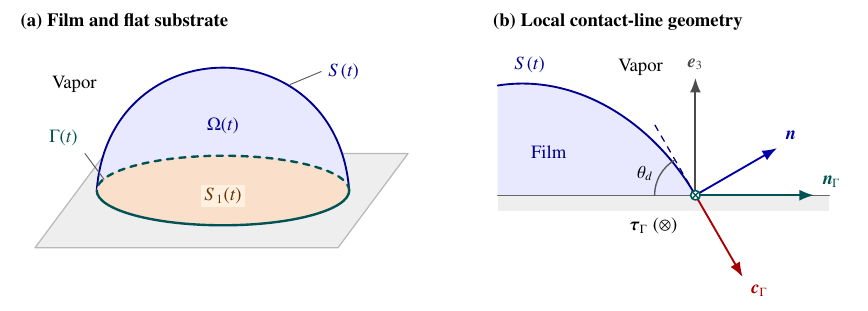}
 \caption{Geometry of SSD on a flat substrate.
 (a) Film--vapor interface $S(t)$, wetted region $S_1(t)$, film domain
 $\Omega(t)$, and contact line $\Gamma(t)$ (dashed at the rear).
 (b) Section in the $(\nGamma,\evec)$ plane showing $\nvec$,
 $\cGamma$, and the dynamic contact angle $\theta_d$; the tangent
 $\boldsymbol\tau_\Gamma$ points into the page ($\otimes$).}
 \label{fig:ssd-geometry}
\end{figure}

Solid-state dewetting has been modeled at both atomistic and continuum scales. 
At the atomistic scale, SSD has been
simulated using lattice-based kinetic Monte Carlo
methods~\cite{CuriottoEtAl2022,PierreLouisChameSaito2009,DufayPierreLouis2011}.
At the continuum scale, phase-field models represent the film--vapor
interface as a diffuse layer and describe its evolution with a
Cahn--Hilliard equation~\cite{JiangBaoThompsonSrolovitz2012}.
However, sharp-interface models explicitly track the exact moving film--vapor interface
and its contact with the substrate~\cite{WangJiangBaoSrolovitz2015,JZB2020}.
In this paper, we consider a
three-dimensional sharp-interface model with isotropic surface energy.
It couples surface diffusion along the film--vapor interface to contact-line
migration on the flat substrate
$S_{\mathrm{sub}}=\{\boldsymbol x=(x_1,x_2,x_3)^T\in\R^3:x_3=0\}$.
At time $t$, the film--vapor interface $S(t)$ and the wetted region
$S_1(t)$ on the substrate enclose the film domain $\Omega(t)$ and meet
along the contact line
$\Gamma(t)=\partial S(t)=\partial S_1(t)$; see Fig.~\ref{fig:ssd-geometry}(a). 

Throughout, we assume that $S(t)$ is a smooth, orientable embedded surface 
and that its boundary $\Gamma(t)$ is a simple closed curve.
We parametrize $S(t)$ by an orientation-preserving
diffeomorphism $\X_t:=\X(\cdot,t):S(0)\to S(t)$ that is smooth up to
the boundary. Its trace $\X_t^\Gamma:=\X_t|_{\Gamma(0)}$ parametrizes
the contact line $\Gamma(t)$.
Let $\nvec$ be the outward unit normal to $S(t)$, $\cGamma$ its outward
unit conormal on $\Gamma(t)$, and $\nGamma$ the outward unit normal to
$\Gamma(t)$ in the substrate plane. We orient the unit tangent
$\boldsymbol\tau_\Gamma$ counterclockwise when viewed from above and
set $\evec=(0,0,1)^T$. The dynamic contact angle $\theta_d$ , measured through the
film, satisfies $\cos\theta_d=\cGamma\cdot\nGamma$; see
Fig.~\ref{fig:ssd-geometry}(b).

We introduce the surface differential operators and geometric quantities
used in the sharp-interface model. On a smooth surface $S$ with
unit normal $\nvec$, the surface gradient of a smooth function $f$ is
$\nabla_S f=(\boldsymbol I-\nvec\nvec^T)\nabla\widetilde f$, where $\widetilde f$ is a smooth extension of $f$ and
$\boldsymbol I$ is the $3\times3$ identity. Then the surface Laplacian is defined via
$ \Delta_S f=\nabla_S\cdot\nabla_S f$. We also write
$\partial_{\boldsymbol v}f=\nabla_S f\cdot\boldsymbol v$ for tangential direction
$\boldsymbol v$, and $\mathcal H=\nabla_S\cdot\nvec$ for the mean
curvature. The operators act componentwise on vector fields.

The sharp-interface model~\cite{JZB2020,BZ2023}, expressed through
normal velocities, reads
\begin{subequations}\label{eq:model}
\begin{modelconditions}
 \item \textit{Bulk equations:}
 \begin{equation}\label{eq:model-bulk}
  \makebox[0.44\linewidth][c]{$\displaystyle
    \nvec\cdot(\partial_t\X_t\circ\X_t^{-1})=\Delta_{S(t)}\mathcal H,
    \quad \mathcal H\nvec=-\Delta_{S(t)}\operatorname{id}_{S(t)},
  $}\;\makebox[4em][l]{$\quad\text{on }S(t).$}
 \end{equation}
 \item \textit{Contact-line attachment condition:}
 \begin{equation}\label{eq:model-contact-line}
  \makebox[0.44\linewidth][c]{$\operatorname{id}_{\Gamma(t)}\cdot\evec=0,$}
  \;\makebox[4em][l]{$\quad\text{on }\Gamma(t).$}
 \end{equation}
 \item \textit{Relaxed contact-angle condition:}
 \begin{equation}\label{eq:model-contact-angle}
  \makebox[0.44\linewidth][c]{$\displaystyle
    \nGamma\cdot\bigl(\partial_t\X_t^\Gamma\circ(\X_t^\Gamma)^{-1}\bigr)
    =-\eta(\cGamma\cdot\nGamma-\sigma),
  $}\;\makebox[4em][l]{$\quad\text{on }\Gamma(t),$}
  \end{equation}
 \item \textit{Zero-mass-flux condition:}
 \begin{equation}\label{eq:model-flux}
  \makebox[0.44\linewidth][c]{$\cGamma\cdot\nabla_{S(t)}\mathcal H=0,$}
  \;\makebox[4em][l]{$\quad\text{on }\Gamma(t).$}
  \end{equation}
\end{modelconditions}
\end{subequations}
Here $\theta_Y\in(0,\pi)$ is the equilibrium Young angle determined by
the interfacial energies, $\sigma=\cos\theta_Y\in(-1,1)$, and $\eta>0$
is the contact-line mobility.
We take $\X_0=\operatorname{id}_{S(0)}$ and
$\X_0^\Gamma=\operatorname{id}_{\Gamma(0)}$. In \eqref{eq:model},
equation \eqref{eq:model-bulk} prescribes the surface normal velocity, 
and \eqref{eq:model-contact-angle} prescribes the in-plane normal velocity of the contact line. 
Thus tangential motion is allowed to reparametrize
the surface and the contact line. In this model, the interfacial energy is given by
\begin{equation}\label{eq:energy}
 W(t)=|S(t)|-\sigma|S_1(t)|.
\end{equation}
Smooth solutions of \eqref{eq:model} conserve the film volume and dissipate energy \eqref{eq:energy}:
\begin{equation}\label{eq:model-structure-intro}
 \frac{\mathrm d|\Omega(t)|}{\mathrm dt}=0,\qquad
 \frac{\mathrm dW}{\mathrm dt}
 =-\int_{S(t)}|\nabla_{S(t)}\mathcal H|^2\dt S(t)
  -\frac1\eta\int_{\Gamma(t)}
       \bigl[(\partial_t\X_t^\Gamma\circ(\X_t^\Gamma)^{-1})
                \cdot\nGamma\bigr]^2\dt\Gamma(t)\le0.
\end{equation}
The two dissipation terms arise from
surface diffusion and contact-line migration, respectively. For further details
of the sharp interface model, see~\cite{JZB2020,BZ2023}.

Parametric finite element methods (PFEMs) have been widely used to
simulate moving interfaces in SSD and other free-boundary problems.
Barrett, Garcke, and N\"urnberg (BGN) pioneered a parametric
formulation for fourth-order flows of planar curves, including surface
diffusion~\cite{BGN2007}, and extended it to mean curvature flow and
surface diffusion in three dimensions~\cite{BGN2008}. By coupling the
normal velocity law to a weak equation for curvature, they obtained
schemes that dissipate surface energy and induce tangential motion of
the mesh vertices, which helps maintain mesh quality.
For closed interfaces, surface diffusion dissipates surface energy and
conserves the enclosed area in two dimensions or the enclosed volume in
three dimensions.  Bao and
Zhao~\cite{BZ2021} achieved both properties at each time step by
introducing a time-averaged normal into the BGN scheme. This time-averaging
technique has since been applied to a range of moving-interface
problems~\cite{BL2025,BGNZ2023,Nuernberg2023MS,EtoGarckeNuernberg2024}.
More recently, Garcke et al.~\cite{GNPZ2025} combined the BGN formulation
with the time-averaged normal to construct structure-preserving
schemes for surface diffusion using isoparametric elements of arbitrary degree.
For applications of PFEMs to a wider range of geometric flows,
see~\cite{BaoLiWangWillmore2025,GarckeLiNuernbergZhaoIEQ2026}.

In SSD, PFEMs differ in how they couple surface diffusion to contact-line
motion on the substrate. For planar films with isotropic or anisotropic
surface energy, an early semi-implicit PFEM first updates the two contact
points and then advances the film interface using their new
positions~\cite{BJWZ2017}. Its three-dimensional extension similarly
updates the contact line before the film surface~\cite{ZJB2020}.
A later PFEM for planar isotropic SSD incorporates the relaxed
contact-angle law into the weak formulation, allowing the interface
and its endpoints to advance together in an unconditionally
energy-stable scheme~\cite{ZJB2021}. This formulation was extended to
three dimensions, including anisotropic surface energies of Riemannian
metric form~\cite{BZ2023}. More recent PFEMs for
planar SSD conserve film area and dissipate energy on both
flat~\cite{LLP2023} and curved substrates~\cite{BLZ2025}.

The PFEMs reviewed above are first order in time. For closed curves and
surfaces, recent works have focused on the higher-order time discretizations, including backward differentiation
methods (BDF), Crank--Nicolson leapfrog methods, and predictor--corrector
methods~\cite{KLL2019,GL2025,JSZ2024CN,JSZZ2025}.
For planar SSD, Gan et al.~\cite{GTW2025} used BDF and predictor--corrector
schemes for isotropic surface energy, while Gu et al.~\cite{GGL2026}
developed BDF schemes for anisotropic surface energies.
For these methods, the challenge is to retain exact conservation of enclosed
area or volume and dissipation of surface energy at high temporal order.
Bao et al.~\cite{BLW2026} recently introduced a local pullback framework
for geometric flows on closed interfaces. In their conformal formulation,
they pull the surface evolution equations back to a given reference
domain $S(s)$ via the local flow map $\X_{s,t}\colon S(s)\to S(t)$.
All stages of a Runge–Kutta (RK) step are posed on $S(s)$ and use the same finite element space.
 Based on this framework, they developed
arbitrarily high-order RK schemes for surface diffusion that
conserve enclosed area or volume and dissipate surface energy.

In this work, we extend the conformal pullback to the three-dimensional
isotropic SSD model \eqref{eq:model} on a flat substrate and develop
arbitrarily high-order structure-preserving PFEMs. We use $\X_{s,t}$
and its trace $\X^\Gamma_{s,t}=\X_{s,t}|_{\Gamma(s)}$ to pull the surface
equations and the moving contact-line conditions back to $S(s)$ and
$\Gamma(s)$, respectively. For smooth interfaces of disk topology, we
prove that the pulled-back system enforces conformality of $\X_{s,t}$
and recovers the original model on $S(t)$ and $\Gamma(t)$. We discretize
the weak formulation with high-order isoparametric elements in space
and RK collocation in time. The time-averaged surface and boundary
normal--Jacobian vectors represent the exact changes in film volume
and wetted area, respectively. The resulting nonlinear scheme conserves
film volume, and algebraic stability yields
energy dissipation. We also develop a robust, energy-stable
predictor--corrector scheme whose linear corrector can use stage geometry
supplied by different predictors. We prove unique solvability of the resulting
linear systems under moderate conditions. The predictor--corrector
update generally changes the film volume and dissipates energy for
algebraically stable RK methods.
We compare the two schemes in convergence tests and numerical simulations.

The paper is organized as follows.
Section~\ref{sec:continuous} derives the continuous pullback and weak
formulations and establishes their equivalence and properties.
Section~\ref{sec:discrete} develops the nonlinear fully discrete scheme and
proves volume conservation and energy dissipation.
Section~\ref{sec:energy-stable} develops the predictor--corrector method and proves
energy stability and well-posedness.
Section~\ref{sec:numerics} compares the two schemes in convergence tests
and simulations of thin-film dewetting.
Conclusions are given in Section~\ref{sec:conclusion}.

\section{Continuous pullback formulation}\label{sec:continuous}

\subsection{Local pullback flow maps and conformal identities}
Fix a reference time $s\in[0,T)$. Using the surface map $\X_t$ and
its boundary trace $\X_t^\Gamma$ from Section~\ref{sec:introduction},
define, for $t\in[s,T]$, the local flow map~\cite{BLW2026}
\begin{equation}\label{eq:map}
 \X_{s,t}:=\X_t\circ\X_s^{-1}:S(s)\longrightarrow S(t),
 \qquad \X_{s,s}=\Id_{S(s)}.
\end{equation}
The contact-line map is the trace
$\X^\Gamma_{s,t}:=\X_{s,t}|_{\Gamma(s)}$, so
$\X^\Gamma_{s,s}=\Id_{\Gamma(s)}$. For clarity, we define the following notations. We write $\mathcal H$ for
the mean curvature on $S(t)$ and use $\nvec$ and $\nvec_{S(s)}$ for the
outward unit normals on $S(t)$ and $S(s)$, respectively. The outward unit
conormal and unit tangent are $(\cGamma,\boldsymbol\tau_\Gamma)$ on
$\Gamma(t)$ and $(\boldsymbol c_{\Gamma(s)},\boldsymbol\tau_{\Gamma(s)})$
on $\Gamma(s)$. The in-plane outward unit normal to $\Gamma(t)$ is
$\nGamma$. Fig.~\ref{fig:ssd-geometry} shows the orientation conventions.
We use the same symbols for quantities on $S(t)$ and $\Gamma(t)$ and for
their compositions with $\X_{s,t}$ and $\X^\Gamma_{s,t}$, respectively.
We write $\partial_{\Gamma(s)}$ for differentiation with respect to
oriented arclength along $\Gamma(s)$.

The maps $\X_{s,t}:S(s)\to S(t)$ and
$\X^\Gamma_{s,t}:\Gamma(s)\to\Gamma(t)$ induce area and arclength
Jacobians, respectively. Let
$(\boldsymbol t_1,\boldsymbol t_2)$ be a local positively oriented
orthonormal tangent frame on $S(s)$. The corresponding normal--Jacobian
vectors induced by $\X_{s,t}$ and $\X^\Gamma_{s,t}$ are
\begin{equation}\label{eq:N}
 \Nvec:=\partial_{\boldsymbol t_1}\X_{s,t}\times
  \partial_{\boldsymbol t_2}\X_{s,t},
 \qquad
 \Nvec_\Gamma:=\partial_{\Gamma(s)}\X^\Gamma_{s,t}\times\evec.
\end{equation}
The corresponding surface and arclength Jacobians are $J:=|\Nvec|$ and
$j:=|\Nvec_\Gamma|$, respectively; both are positive by regularity.
The definition gives $\Nvec = J \nvec$, $\Nvec_{\Gamma}= j\nvec_{\Gamma}$ 
and $\partial_{\Gamma(s)} \X_{s,t}^{\Gamma} = j \boldsymbol{\tau}_{\Gamma}$.
Since $\X^\Gamma_{s,t}=\X_{s,t}|_{\Gamma(s)}$, it follows that
$\partial_{\boldsymbol\tau_{\Gamma(s)}}\X_{s,t}
=\partial_{\Gamma(s)}\X^\Gamma_{s,t} = j\boldsymbol{\tau}_{\Gamma}$.
The Jacobians transform the measures by
$\mathrm dS(t)=J\,\mathrm dS(s)$ and
$\mathrm d\Gamma(t)=j\,\mathrm d\Gamma(s)$, where $\mathrm dS(r)$ and
$\mathrm d\Gamma(r)$ are the surface and arclength measures on $S(r)$
and $\Gamma(r)$, respectively, for $r=s,t$.

\begin{definition}[Conformal map]\label{def:conformal}
The map $\X_{s,t}:S(s)\to S(t)$ is conformal if
\begin{equation}\label{eq:conformality}
 (\nabla_{S(s)}\X_{s,t})^T\nabla_{S(s)}\X_{s,t}
 =J(\boldsymbol I-\nvec_{S(s)}\nvec_{S(s)}^T)
 \qquad\text{on }S(s).
\end{equation}
\end{definition}
The conformal map $\X_{s,t}$ preserves angles between tangent vectors; in
particular, orthogonal tangent directions on $S(s)$ remain orthogonal
on $S(t)$.  For surfaces with
boundary, the map satisfies the following bulk and boundary identities.

\begin{lemma}[Conformal pullback identities]\label{lem:pullback}
Let $\X_{s,t}$ be conformal and let $f$ be a smooth scalar field on
$S(t)$. Then
\begin{align}
 &J(\Delta_{S(t)}f)\circ\X_{s,t}
 =\Delta_{S(s)}(f\circ\X_{s,t}),\quad\text{on }S(s),
 \label{eq:pullback-identities}\\
 &\partial_{\boldsymbol c_{\Gamma(s)}}\X_{s,t}
 =j\cGamma,\quad\qquad \qquad \qquad \quad\text{on }\Gamma(s),
 \label{eq:conformal-conormal-map}\\
 &j(\partial_{\cGamma}f)\circ\X^\Gamma_{s,t}
 =\partial_{\boldsymbol c_{\Gamma(s)}}(f\circ\X_{s,t}),
 \quad\quad\text{on }\Gamma(s).\label{eq:conformal-boundary-jacobian}
\end{align}
Conormal derivatives are taken on the corresponding surfaces and
evaluated at their boundaries.
\end{lemma}

\begin{proof}
Identity \eqref{eq:pullback-identities} follows from the local
conformal pullback formula in \cite{BLW2026}, which also
applies to surfaces with boundary.

For the boundary identities, fix $p\in\Gamma(s)$. For any $v,w\in T_pS(s)$,
 identity \eqref{eq:conformality} gives
\begin{equation}\label{eq:conformal-tangent-inner}
 \partial_{\boldsymbol v}\X_{s,t}(p)\cdot
 \partial_{\boldsymbol w}\X_{s,t}(p)=\boldsymbol v^T
 \bigl[(\nabla_{S(s)}\X_{s,t})^T
       \nabla_{S(s)}\X_{s,t}\bigr](p)\boldsymbol w
 =J(p)\,\boldsymbol v\cdot\boldsymbol w.
\end{equation}
Applying this identity to the orthonormal pair
$(\boldsymbol\tau_{\Gamma(s)},\boldsymbol c_{\Gamma(s)})$ on the boundary $\Gamma(s)$, and using
$\partial_{\boldsymbol\tau_{\Gamma(s)}}\X_{s,t} = \partial_{\Gamma(s)} \X^{\Gamma}_{s,t}
=j\boldsymbol\tau_\Gamma$, gives
\begin{equation}\label{eq:conformal-boundary-frame}
 |\partial_{\boldsymbol c_{\Gamma(s)}}\X_{s,t}|^2
 =|\partial_{\boldsymbol\tau_{\Gamma(s)}}\X_{s,t}|^2=J=j^2,
 \qquad
 \partial_{\boldsymbol c_{\Gamma(s)}}\X_{s,t}\cdot
 \partial_{\boldsymbol\tau_{\Gamma(s)}}\X_{s,t}=0.
\end{equation}
The derivative $\partial_{\boldsymbol c_{\Gamma(s)}}\X_{s,t}(p)$
lies in the tangent plane of $S(t)$ at $\X_{s,t}(p)$. By
\eqref{eq:conformal-boundary-frame}, it has length $j$ and is
orthogonal to $\boldsymbol\tau_\Gamma$. Thus $\partial_{\mathbf 
c_{\Gamma(s)}}\X_{s,t}=\pm j\boldsymbol c_\Gamma$. The differential 
of $\X_{s,t}$ preserves orientation and maps $\boldsymbol\tau_{\Gamma(s)}$ to $j\boldsymbol\tau_\Gamma$. Since $j>0$, the positive sign holds, proving \eqref{eq:conformal-conormal-map}.

Finally, the chain rule and \eqref{eq:conformal-conormal-map} give
\begin{equation}\label{eq:conormal-chain-rule}
\begin{aligned}
 \partial_{\boldsymbol c_{\Gamma(s)}}(f\circ\X_{s,t})=\bigl((\nabla_{S(t)}f)\circ\X^\Gamma_{s,t}\bigr)\cdot
   \partial_{\boldsymbol c_{\Gamma(s)}}\X_{s,t}=j(\partial_{\cGamma}f)\circ\X^\Gamma_{s,t},
 \qquad\text{on }\Gamma(s),
\end{aligned}
\end{equation}
which proves \eqref{eq:conformal-boundary-jacobian}.
\end{proof}

\subsection{Pullback formulation and equivalence}
Before we pull back model~\eqref{eq:model}, we rewrite the relaxed
contact-angle condition \eqref{eq:model-contact-angle} in an equivalent Robin form.

\begin{lemma}[Robin form of the relaxed contact-angle condition]\label{lem:contact-angle-robin}
The contact-angle condition \eqref{eq:model-contact-angle} is equivalent to
\begin{equation}\label{eq:contact-angle-robin}
 (\boldsymbol I-\evec\evec^T)\cGamma
 =\left[\sigma- \frac1\eta
   \left(\partial_t\X_t^\Gamma\circ(\X_t^\Gamma)^{-1}\right)
   \cdot\nGamma\right]\nGamma,
 \qquad\text{on }\Gamma(t).
\end{equation}
\end{lemma}
\begin{proof}
  Firstly, suppose \eqref{eq:model-contact-angle} holds. At each point of $\Gamma(t)$,
$(\boldsymbol\tau_\Gamma,\nGamma,\evec)$ is an orthonormal basis.
And since $\cGamma\cdot\boldsymbol\tau_\Gamma=0$, we have 
$
 \cGamma=(\cGamma\cdot\evec)\evec+(\cGamma\cdot\nGamma)\nGamma
$.  Together with \eqref{eq:model-contact-angle}, one derives
\begin{equation}\label{eq:contact-normal-relation}
 \begin{aligned}
 (\boldsymbol I-\evec\evec^T)\cGamma = (\cGamma\cdot\nGamma)\nGamma=\left[\sigma-\frac1\eta
 \left(\partial_t\X_t^\Gamma\circ(\X_t^\Gamma)^{-1}\right)
 \cdot\nGamma\right]\nGamma,
 \end{aligned}
\end{equation}
which gives \eqref{eq:contact-angle-robin}. Conversely, taking the scalar product of
\eqref{eq:contact-angle-robin} with
$\nGamma$, and using $\nGamma\cdot\evec=0$ and $|\nGamma|=1$, gives
\begin{equation}\label{eq:contact-robin-normal-component}
 \cGamma\cdot\nGamma=\sigma- \frac1\eta
 \left(\partial_t\X_t^\Gamma\circ(\X_t^\Gamma)^{-1}\right)
 \cdot\nGamma.
\end{equation}
Rearranging this equality recovers \eqref{eq:model-contact-angle}.
\end{proof}

Now, we suppose that $\X_{s,t}$ is conformal. For fixed $s$, the velocity
$\partial_t\X_{s,t}
=(\partial_t\X_t\circ\X_t^{-1})\circ\X_{s,t}$ on $S(s)$.
The contact-line velocity is its trace,
$\partial_t\X^\Gamma_{s,t}
=\left.\partial_t\X_{s,t}\right|_{\Gamma(s)}$. With the \textit{conformal local pullback flow map} $\X_{s,t}$, the
four parts of \eqref{eq:model} are pulled back as follows.
\begin{subequations}\label{eq:model-pullback}
\begin{modelconditions}
 \item \textit{Bulk equations.}
 Applying \eqref{eq:pullback-identities} to $\mathcal H$ and, componentwise,
 to $\operatorname{id}_{S(t)}$, and using $\Nvec=J\nvec$, gives
 \begin{equation}\label{eq:model-bulk-pullback}
  \makebox[0.44\linewidth][c]{$\displaystyle
    \Nvec\cdot\partial_t\X_{s,t}=\Delta_{S(s)}\mathcal H,
    \quad \mathcal H\Nvec=-\Delta_{S(s)}\X_{s,t},
  $}\;\makebox[4em][l]{$\text{on }S(s).$}
 \end{equation}
 \item \textit{Contact-line attachment condition.}
 Since $\operatorname{id}_{\Gamma(t)}\circ\X^\Gamma_{s,t}
 =\X^\Gamma_{s,t}$, the pulled-back attachment condition reads
 \begin{equation}\label{eq:model-contact-line-pullback}
  \makebox[0.44\linewidth][c]{$\X^\Gamma_{s,t}\cdot\evec=0,$}
  \;\makebox[4em][l]{$\text{on }\Gamma(s).$}
 \end{equation}
 \item \textit{Relaxed contact-angle condition.}
  Substituting $\partial_{\boldsymbol c_{\Gamma(s)}}\X_{s,t}=
  j\boldsymbol c_\Gamma$ and $\Nvec_\Gamma=j\nvec_\Gamma$ into  
  \eqref{eq:contact-angle-robin}, gives
 \begin{equation}\label{eq:model-contact-angle-pullback}
  \makebox[0.44\linewidth][c]{$\displaystyle
    (\boldsymbol I-\evec\evec^T)\partial_{\boldsymbol c_{\Gamma(s)}}\X_{s,t}
    =\left[\sigma-\frac{\partial_t\X^\Gamma_{s,t}\cdot\Nvec_\Gamma}{\eta j}\right]\Nvec_\Gamma,
  $}\;\makebox[4em][l]{$\text{on }\Gamma(s).$}
 \end{equation}

 \item \textit{Zero-mass-flux condition.}
 Applying \eqref{eq:conformal-boundary-jacobian} to $\mathcal H$ gives the pulled-back zero-flux condition
 \begin{equation}\label{eq:model-flux-pullback}
  \makebox[0.44\linewidth][c]{$\partial_{\boldsymbol c_{\Gamma(s)}}\mathcal H=0,$}
  \;\makebox[4em][l]{$\text{on }\Gamma(s).$}
 \end{equation}
\end{modelconditions}
\end{subequations}

We next establish the equivalence of \eqref{eq:model-pullback} and
\eqref{eq:model} for surfaces of disk topology. The following
conformality criterion is used.

\begin{lemma}[Conformality criterion on a disk]\label{lem:disk-conformal}
Let $S(s)$ be diffeomorphic to a closed disk. Then
$\X_{s,t}$ is conformal if and only if the following conditions hold on
$S(s)$ and $\Gamma(s)$, respectively:
\begin{equation}\label{eq:hopf-conditions}
 (\boldsymbol I-\nvec\nvec^T)\Delta_{S(s)}\X_{s,t}= \boldsymbol 0,
 \qquad
 \partial_{\boldsymbol c_{\Gamma(s)}}\X_{s,t}\cdot
 \partial_{\boldsymbol\tau_{\Gamma(s)}}\X_{s,t}=0.
\end{equation}
\end{lemma}
\begin{proof}
If $\X_{s,t}$ is conformal, apply \eqref{eq:pullback-identities} to
$\operatorname{id}_{S(t)}$ componentwise. As
$\Delta_{S(t)}\operatorname{id}_{S(t)}=-\mathcal H\nvec$, we obtain
$\Delta_{S(s)}\X_{s,t}=-J\mathcal H\nvec$, thus $(\boldsymbol I-\nvec\nvec^T)\Delta_{S(s)}\X_{s,t}= \boldsymbol 0$, which yields the first condition on $S(s)$. The second condition is
\eqref{eq:conformal-boundary-frame}.

Conversely, uniformization gives a smooth conformal diffeomorphism
$\psi:\overline{\mathbb D}\to S(s)$ from the closed unit disk~\cite{Jost2006}.
In the isothermal coordinates $z=x+\mathrm i y$, we have
$\psi^*g_{S(s)}=\lambda^2(dx^2+dy^2)$ with $\lambda>0$, where $g_{S(s)}$ is the local metric on $S(s)$.
Set $\boldsymbol u=\X_{s,t}\circ\psi$. By the first condition in
\eqref{eq:hopf-conditions}, $\Delta_{\mathbb D}\boldsymbol u
=\lambda^2(\Delta_{S(s)}\X_{s,t})\circ\psi$ is normal to $S(t)$.
With $\partial_z=(\partial_x-\mathrm i\partial_y)/2$ and
$\partial_{\bar z}=(\partial_x+\mathrm i\partial_y)/2$, we have $\Delta_{\mathbb D} \boldsymbol u =4\partial_{\bar z} \partial_z \boldsymbol u $. 
Set $q=\partial_z\boldsymbol u\cdot\partial_z\boldsymbol u$. Then
\begin{equation*}
 \partial_{\bar z}q
 =2\partial_{\bar z}\partial_z\boldsymbol u\cdot\partial_z\boldsymbol u
 =\tfrac12\Delta_{\mathbb D}\boldsymbol u\cdot\partial_z\boldsymbol u=0.
\end{equation*}
The last equality follows because $\Delta_{\mathbb D} u$ is normal to $S(t)$ and both the real 
and imaginary parts of $\partial_z u$ are tangent to $S(t)$.

In polar coordinates $z=re^{\mathrm i\theta}$, $\partial_\theta\psi$
is tangent to $\Gamma(s)$ on the unit circle, and $\partial_r\psi$ is
conormal by conformality. By the chain rule and the second condition in
\eqref{eq:hopf-conditions},
$\partial_r\boldsymbol u\cdot\partial_\theta\boldsymbol u=0$ on the boundary $|z| = 1$.
Using $2z\partial_z=r\partial_r-\mathrm i\partial_\theta$ yields
\[
 \operatorname{Im}(z^2q)
 =-\tfrac12\partial_r\boldsymbol u\cdot\partial_\theta\boldsymbol u
 =0,\qquad |z|=1.
\]
The maximum principle gives $\operatorname{Im}(z^2q)=0$ in $\mathbb D$.
The holomorphic function $z^2q$ is then constant and vanishes at $z=0$,
so $q\equiv 0$ on $\overline{\mathbb D}$ by continuity. Expanding
$q=\tfrac14(|\partial_x\boldsymbol u|^2-|\partial_y\boldsymbol u|^2
-2\mathrm i\,\partial_x\boldsymbol u\cdot\partial_y\boldsymbol u)$ gives
$|\partial_x\boldsymbol u|=|\partial_y\boldsymbol u|$ and
$\partial_x\boldsymbol u\cdot\partial_y\boldsymbol u=0$. Thus $\boldsymbol u$ and
$\X_{s,t}=\boldsymbol u\circ\psi^{-1}$ are conformal.
\end{proof}

\begin{theorem}[Equivalence of the conformal formulation]\label{prop:disk-equivalence}
Let $S(s)$ have disk topology and let $\X_{s,t}$ be the local flow map
defined in \eqref{eq:map}. Suppose that $(\X_{s,t},\mathcal H)$ is
smooth on $S(s)\times[s,T)$. Then $(\X_{s,t},\mathcal H)$ satisfies the
pulled-back system \eqref{eq:model-pullback} if and only if $\X_{s,t}$ is
conformal and $(\X_t,\mathcal H)$ satisfies \eqref{eq:model} for $t\in[s,T)$.
\end{theorem}
\begin{proof}
If $\X_{s,t}$ is conformal and \eqref{eq:model} holds, the derivation
above gives \eqref{eq:model-pullback}. Conversely, suppose \eqref{eq:model-pullback} holds.
The curvature equation in \eqref{eq:model-bulk-pullback} gives the first condition in \eqref{eq:hopf-conditions}. 
By the geometric relation and attached condition, we have $ \boldsymbol{\tau}_{\Gamma} \cdot \Nvec_{\Gamma} =0$ 
and $ \boldsymbol{\tau}_{\Gamma} \cdot \boldsymbol{e}_3=0$. Multipling \eqref{eq:model-contact-angle-pullback} with
$\boldsymbol\tau_\Gamma$ and using
$\partial_{\boldsymbol\tau_{\Gamma(s)}}\X_{s,t}
=j\boldsymbol\tau_\Gamma$ yields
\begin{equation*}
   0=\bigl[(\boldsymbol I-\evec\evec^T)
 \partial_{\boldsymbol c_{\Gamma(s)}}\X_{s,t}\bigr]
 \cdot\boldsymbol\tau_\Gamma
 =\partial_{\boldsymbol c_{\Gamma(s)}}\X_{s,t}\cdot  \boldsymbol{\tau}_{\Gamma}= \frac1j\partial_{\boldsymbol c_{\Gamma(s)}}\X_{s,t}\cdot
 \partial_{\boldsymbol\tau_{\Gamma(s)}}\X_{s,t}.
\end{equation*}
Lemma~\ref{lem:disk-conformal} now gives the conformality of
$\X_{s,t}$.

Under conformality, the derivation of \eqref{eq:model-pullback} from
\eqref{eq:model} is reversible because the pullback maps are diffeomorphisms
with $J,j>0$ . In particular, \eqref{eq:pullback-identities}
and $\Nvec=J\nvec$ turn the second equation in \eqref{eq:model-bulk-pullback} into
$\mathcal H\nvec=-\Delta_{S(t)}\operatorname{id}_{S(t)}$ on $S(t)$,
identifying $\mathcal H$ as the mean curvature of $S(t)$. Thus $(\X_t,\mathcal H)$
satisfies \eqref{eq:model} for $t\in[s,T)$.
\end{proof}
\begin{remark}
The conformal pullback requires a global conformal diffeomorphism
$\X_{s,t}:S(s)\to S(t)$. For smooth surfaces of disk topology,
uniformization guarantees the existence of such a map at each fixed
$t$~\cite{Jost2006}. For other topologies, a smooth deformation can
preserve the topology while changing the conformal invariants of the
surface~\cite{IwaniecOnninen2012}. If these invariants differ between
$S(s)$ and $S(t)$, no global conformal diffeomorphism exists between them.
Extending the equivalence in Theorem~\ref{prop:disk-equivalence} to
other topologies therefore requires additional geometric assumptions.
\end{remark}

\subsection{Conformal weak formulation and its properties}
For a smooth surface $S$ with boundary $\Gamma=\partial S$, define
\begin{equation*}
   (u,v)_S=\int_S uv\dt S,\qquad
 (u,v)_\Gamma=\int_\Gamma uv\dt\Gamma,\qquad
 \|u\|_S^2=(u,u)_S,
\end{equation*}
where $u, v$ are scalar functions on $S$ and $\mathrm dS$ and $\mathrm d\Gamma$ are the surface and arclength
measures. For vector-valued functions, the
integrand is the Euclidean dot product, and for matrix-valued functions it is the
Frobenius product $\boldsymbol U:\boldsymbol V
=\sum_{i,j}U_{ij}V_{ij}$.
Let $L^2(S)$ be the square-integrable functions on $S$, and define
$H^1(S)=\{u\in L^2(S):\nabla_Su\in[L^2(S)]^3\}$. Set
\begin{equation}\label{eq:space-current}
 \mathbb X(S)=\{\boldsymbol\omega\in[H^1(S)]^3:
                         \boldsymbol\omega\cdot\evec=0\text{ on }\partial S\},
\end{equation}
The constraint is imposed on the trace of $\boldsymbol\omega$ on $\Gamma$,
so the boundary test vectors are tangent to the substrate.

Multiplying the first equation in \eqref{eq:model-bulk-pullback} by
$\phi\in H^1(S(s))$ and integrating by parts yields
\[
\begin{aligned}
 (\Nvec\cdot\partial_t\X_{s,t},\phi)_{S(s)}
  =-(\nabla_{S(s)}\mathcal H,\nabla_{S(s)}\phi)_{S(s)}
 +(\partial_{\boldsymbol c_{\Gamma(s)}}\mathcal H,\phi)_{\Gamma(s)} =-(\nabla_{S(s)}\mathcal H,\nabla_{S(s)}\phi)_{S(s)},
\end{aligned}
\]
where the last equality follows from the zero-flux condition
\eqref{eq:model-flux-pullback}.

For the second equation in \eqref{eq:model-bulk-pullback}, let
$\boldsymbol\omega\in\mathbb X(S(s))$. Integration by parts,
$\boldsymbol\omega\cdot\evec=0$ on $\Gamma(s)$, and the contact-angle condition
\eqref{eq:model-contact-angle-pullback} give
\[
\begin{aligned}
 (\mathcal H\Nvec,\boldsymbol\omega)_{S(s)}
 ={}&(\nabla_{S(s)}\X_{s,t},\nabla_{S(s)}\boldsymbol\omega)_{S(s)}
 -(\partial_{\boldsymbol c_{\Gamma(s)}}\X_{s,t},
   \boldsymbol\omega)_{\Gamma(s)}\\
 ={}&(\nabla_{S(s)}\X_{s,t},\nabla_{S(s)}\boldsymbol\omega)_{S(s)}
 -((\boldsymbol I-\evec\evec^T)\partial_{\boldsymbol c_{\Gamma(s)}}\X_{s,t},
   \boldsymbol\omega)_{\Gamma(s)}\\
 ={}&(\nabla_{S(s)}\X_{s,t},\nabla_{S(s)}\boldsymbol\omega)_{S(s)}
 -\sigma(\Nvec_\Gamma,\boldsymbol\omega)_{\Gamma(s)}+\frac1\eta\left(
 \frac{\partial_t\X^\Gamma_{s,t}\cdot\Nvec_\Gamma}{j},
 \boldsymbol\omega\cdot\Nvec_\Gamma\right)_{\Gamma(s)}.
\end{aligned}
\]

To sum it up, the conformal weak formulation is to find
$(\X_{s,t},\mathcal H)\in\mathbb X(S(s))\times H^1(S(s))$ such that,
\begin{subequations}\label{eq:conformal-weak}
\begin{align}
 &(\Nvec\cdot\partial_t\X_{s,t},\phi)_{S(s)}
 +(\nabla_{S(s)}\mathcal H,\nabla_{S(s)}\phi)_{S(s)}=0,
 \label{eq:conformal-weak-a}\\
 &(\mathcal H\Nvec,\boldsymbol\omega)_{S(s)}
 =(\nabla_{S(s)}\X_{s,t},\nabla_{S(s)}\boldsymbol\omega)_{S(s)}
   -\sigma(\Nvec_\Gamma,\boldsymbol\omega)_{\Gamma(s)}
 +\frac1\eta
 \left(\frac{\partial_t\X^\Gamma_{s,t}\cdot\Nvec_\Gamma}{j},
             \boldsymbol\omega\cdot\Nvec_\Gamma\right)_{\Gamma(s)}.
 \label{eq:conformal-weak-b}
\end{align}
\end{subequations}
for all $\phi\in H^1(S(s))$ and
$\boldsymbol\omega\in\mathbb X(S(s))$, with
$\X_{s,s}=\operatorname{id}_{S(s)}$, $t \geq s$. 

\begin{remark}[Relation to the Bao--Zhao weak formulation]\label{rem:weak-pullback}
Alternatively, when $\X_{s,t}$ is conformal,
\eqref{eq:conformal-weak} can be obtained directly by pulling back the
weak formulation of Bao and Zhao~\cite[Eq.~(2.9)]{BZ2023} from $S(t)$
and $\Gamma(t)$ to $S(s)$ and $\Gamma(s)$, respectively.
\end{remark}

The weak formulation conserves volume and dissipates energy.
\begin{theorem}[Volume conservation and energy dissipation]\label{thm:continuous}
Let $S(s)$ have disk topology and let $(\X_{s,t},\mathcal H)$ be a smooth
solution of \eqref{eq:conformal-weak}, with $\X_{s,t}$ an orientation-preserving regular
diffeomorphism. Then
\begin{equation}\label{eq:continuous-structure}
 \frac{\mathrm d}{\mathrm dt}|\Omega(t)|=0,\qquad
 \frac{\mathrm dW}{\mathrm dt}
 =-\|\nabla_{S(s)}\mathcal H\|_{S(s)}^2
 -\frac1\eta\int_{\Gamma(s)}
       \frac{(\partial_t\X^\Gamma_{s,t}\cdot\Nvec_\Gamma)^2}{j}\dt\Gamma(s) \le 0, \qquad t \geq s.
\end{equation}
\end{theorem}
\begin{proof}

By the volume transport identity~\cite[Proposition~2.1]{BZ2023},
a change of variables to $S(s)$, and the choice $\phi=1$ in
\eqref{eq:conformal-weak-a}, we obtain
\begin{equation}\label{eq:continuous-volume-transport}
 \frac{\mathrm d}{\mathrm dt}|\Omega(t)|
 =(\Nvec\cdot\partial_t\X_{s,t},1)_{S(s)}
 =-(\nabla_{S(s)}\mathcal H,\nabla_{S(s)}1)_{S(s)}=0.
\end{equation}

For smooth solutions, the weak formulation \eqref{eq:conformal-weak} is
equivalent to \eqref{eq:model-pullback}, so $\X_{s,t}$ is conformal by
Theorem~\ref{prop:disk-equivalence}. Taking the trace of \eqref{eq:conformality}
gives $J=\tfrac12|\nabla_{S(s)}\X_{s,t}|^2$, where
$|\cdot|$ denotes the Frobenius norm.
For the surface area, we therefore differentiate
$|S(t)|=\int_{S(s)}J\dt S(s)=\tfrac12\int_{S(s)}|\nabla_{S(s)}\X_{s,t}|^2\dt S(s)$
at fixed $s$. For the wetted area $|S_1(t)|$, we use the planar transport
identity~\cite[Proposition~2.1]{BZ2023} with $\Nvec_\Gamma=j\nGamma$ and $j \dt \Gamma(s) = \dt \Gamma(t)$.
Combining the two area derivatives yields
\begin{align*}
 \frac{\mathrm dW}{\mathrm dt}
 &=\frac{\mathrm d}{\mathrm dt}|S(t)|
   -\sigma\frac{\mathrm d}{\mathrm dt}|S_1(t)|\\
 &=(\nabla_{S(s)}\X_{s,t},
   \nabla_{S(s)}\partial_t\X_{s,t})_{S(s)}
   -\sigma(\Nvec_\Gamma,\partial_t\X^\Gamma_{s,t})_{\Gamma(s)}\\
 &=-\|\nabla_{S(s)}\mathcal H\|_{S(s)}^2
   -\frac1\eta\int_{\Gamma(s)}
       \frac{(\partial_t\X^\Gamma_{s,t}\cdot\Nvec_\Gamma)^2}{j}\dt\Gamma(s)\le0.
\end{align*}
To obtain the last equality, we test \eqref{eq:conformal-weak-a} with
$\phi=\mathcal H$ and \eqref{eq:conformal-weak-b} with
$\boldsymbol\omega=\partial_t\X_{s,t}$ and sum the resulting identities.
\end{proof}

\section{Fully discrete parametric finite element method}\label{sec:discrete}

Let $N_T\ge1$ and $t_m=m\tau$,  where $\tau=T/N_T$ is the time step and $m=0,1,\ldots,N_T$. At time $t_m$,
we approximate $S(t_m)$ by a connected, oriented isoparametric surface $S^m$ of
degree $k\ge1$, with contact line $\Gamma^m=\partial S^m\subset\{x_3=0\}$.
The simple closed curve $\Gamma^m$ encloses the wetted region $S_1^m$
in the substrate plane, and $S^m\cup S_1^m$ bounds the film domain $\Omega^m$.
On each time interval $[t_m,t_{m+1}]$, we discretize
\eqref{eq:conformal-weak} on the fixed reference surface $S^m$.

\subsection{Discrete geometry and finite element spaces}

Let $\mathcal T^m$ be a conforming, consistently oriented triangulation of $S^m$, 
with $S^m=\bigcup_{K\in\mathcal T^m}K$ ~\cite[Section~3.1]{GNPZ2025}. Each element $K\in\mathcal T^m$
is the image of the reference triangle $\widehat K$ under a one-to-one,
regular, positively oriented map $F_K^m\in[\mathcal P_k(\widehat K)]^3$, where
$\mathcal P_k(\widehat K)$ is the space of polynomials of total degree
at most $k$. The scalar and vector finite element spaces defined on $S^m$ are
\begin{equation}
\begin{aligned}
 \mathbb V^m&=\{\phi^h\in C^0(S^m):
                \phi^h\circ F_K^m\in\mathcal P_k(\widehat K)
                \text{ for every }K\in\mathcal T^m\},\\
 \mathbb X^m&=\{\boldsymbol w_i^h\in[\mathbb V^m]^3:
                 \boldsymbol w_i^h\cdot\evec=0\text{ on }\Gamma^m\}.
\end{aligned}
\label{eq:fe-spaces}
\end{equation}
For $\Y\in\mathbb X^m$, let
$\Y_\Gamma:=\Y|_{\Gamma^m}:\Gamma^m\to S_{\mathrm{sub}}$ and define
\begin{equation*}
 S^h(\Y):=\Y(S^m),\qquad
 \Gamma^h(\Y):=\Y_\Gamma(\Gamma^m).
\end{equation*}
and $S_1^h(\Y)$ denotes the
closed wetted region that $\Gamma^h(\Y)$ encloses in the substrate plane.
We call $\Y$ \emph{admissible} if it is injective on $S^m$ and regular
on each element, and if $S^h(\Y)$ and $S_1^h(\Y)$ meet only along their
common boundary $\Gamma^h(\Y)$ and enclose a film domain
$\Omega^h(\Y)\subset\{x_3>0\}$. The normal induced by $\Y$ on $S^h(\Y)$
must point outward from $\Omega^h(\Y)$.

Derivatives and geometric quantities are defined elementwise on $S^m$
and edgewise on $\Gamma^m$. On each element, choose a local orthonormal
tangent frame with $\boldsymbol t_1^m\times\boldsymbol t_2^m=\boldsymbol n^m$,
the outward unit normal to $S^m$. Along $\Gamma^m$, take the unit tangent
$\boldsymbol\tau_\Gamma^m$ counterclockwise when viewed from above.
For any $\Y\in\mathbb X^m$, define the surface and boundary normal--Jacobian vectors by
\begin{equation}\label{eq:discrete-N}
 \Nvec^h(\Y)=\partial_{\boldsymbol t_1^m}\Y
                    \times\partial_{\boldsymbol t_2^m}\Y,
 \qquad
 \Nvec_\Gamma^{h}(\Y_\Gamma)
 =\partial_{\boldsymbol\tau_\Gamma^m}\Y_\Gamma\times\evec.
\end{equation}
Their lengths give the area and arclength Jacobians
$J^h(\Y):=|\Nvec^h(\Y)|$ and
$j^h(\Y_\Gamma):=|\Nvec_\Gamma^h(\Y_\Gamma)|$, respectively.
For an admissible map $\Y$, both Jacobians are positive.
The unit normal to $S^h(\Y)$ and the in-plane unit normal to
$\Gamma^h(\Y)$ are
\[
 \boldsymbol n^h(\Y):=\frac{\Nvec^h(\Y)}{J^h(\Y)},
 \qquad
 \boldsymbol n_\Gamma^h(\Y_\Gamma)
 :=\frac{\Nvec_\Gamma^h(\Y_\Gamma)}{j^h(\Y_\Gamma)}.
\]
At $\X^m:=\Id_{S^m}$, both Jacobians equal one, and the vectors in
\eqref{eq:discrete-N} reduce to $\boldsymbol n^m$ and the outward
in-plane unit normal $\boldsymbol n_\Gamma^m$ to $\Gamma^m$, respectively.

For an admissible $\Y$, the wetted area, film volume and interfacial energy satisfy
\begin{align}
 |S_1^h(\Y)|&=\frac12\int_{\Gamma^m}
   \Y_\Gamma\cdot\Nvec_\Gamma^h(\Y_\Gamma)\dt\Gamma^m,
 \qquad
 |\Omega^h(\Y)|=\frac13\int_{S^m}\Y\cdot\Nvec^h(\Y)\dt S^m,
 \label{eq:film-volume}\\
 W^h(\Y)&=|S^h(\Y)|-\sigma|S_1^h(\Y)|,\qquad
 |S^h(\Y)|=\int_{S^m}J^h(\Y)\dt S^m.
 \label{eq:film-energy}
\end{align}
We extend \eqref{eq:film-volume} to nonadmissible maps $\Y\in\mathbb X^m$
by taking the two integrals as the definitions of the signed wetted area
$|S_1^h(\Y)|$ and the signed film volume $|\Omega^h(\Y)|$, respectively.

\subsection{Runge--Kutta paths and geometric averages}
We use a Runge--Kutta collocation path on $S^m$ as
in~\cite{BLW2026}. Let $q\ge1$ be
the number of stages, $\theta=(t-t_m)/\tau\in[0,1]$, and
$0\le c_1<\cdots<c_q\le1$ the collocation nodes. Let
$\ell_i\in\mathcal P_{q-1}([0,1])$ be the corresponding Lagrange
polynomials, satisfying $\ell_i(c_j)=\delta_{ij}$. The Runge--Kutta
coefficients are
\begin{equation}\label{eq:RK-coeff}
 a_{ij}=\int_0^{c_i}\ell_j(\theta)\dt\theta,\qquad
 b_i=\int_0^1\ell_i(\theta)\dt\theta,\qquad i,j=1,\ldots,q.
\end{equation}
The Runge--Kutta method is algebraically stable if $b_i\ge0$ and the
symmetric matrix $\mathsf M$ with entries
\begin{equation}\label{eq:rk-stability-matrix}
 \mathsf M_{ij}=b_i a_{ij}+b_j a_{ji}-b_i b_j,
 \qquad i,j=1,\ldots,q,
\end{equation}
is positive semidefinite~\cite{HairerWanner1996}.
Throughout this work, we consider algebraically stable Runge--Kutta
collocation methods. For these methods, $b_i>0$ for every stage.
All sums over stage indices run from $1$ to $q$.

On each time interval, we seek an $\mathbb X^m$-valued collocation polynomial 
$\Y$ of degree at most $q$ with $\Y(0)=\X^m$.
Let $\delta\X^{m,i}:=\tau^{-1}\partial_\theta\Y(c_i)$ denote the stage
velocities. Lagrange
interpolation gives $\partial_\theta\Y(\theta)=\tau\sum_j\ell_j(\theta)
\delta\X^{m,j}$. Integrating from $0$ to $\theta$ yields
\begin{equation}\label{eq:stage-path}
 \Y(\theta)=\X^m+\tau\sum_j
       \left(\int_0^\theta\ell_j(\xi)\dt\xi\right)\delta\X^{m,j}.
\end{equation}
Evaluating \eqref{eq:stage-path} at $\theta=c_i$ and $\theta=1$ and using
\eqref{eq:RK-coeff}, we obtain the stage maps and the step update,
\begin{equation}\label{eq:stage-update}
 \X^{m,i}:=\Y(c_i)=\X^m+\tau\sum_j a_{ij}\delta\X^{m,j},
 \qquad
 \X^{m+1}:=\Y(1)=\X^m+\tau\sum_j b_j\delta\X^{m,j}.
\end{equation}
Since $\delta\X^{m,i}\in\mathbb X^m$, the contact line stays in the
substrate plane. At stage $i$, write
$\Nvec_\Gamma^{m,i}:=\Nvec_\Gamma^h(\X_\Gamma^{m,i})$ and
$j^{m,i}:=|\Nvec_\Gamma^{m,i}|$.
The time-averaged normal--Jacobian vectors on $S^m$ and $\Gamma^m$ are defined as 
\begin{subequations}\label{eq:stage-averages}
\begin{align}
 \overline{\Nvec}^{m,i}
 &=\frac1{b_i}\int_0^1\ell_i(\theta)
                                  \Nvec^h(\Y(\theta))\dt\theta,
 \label{eq:Nbar}\\
 \overline{\Nvec}_\Gamma^{m,i}
 &=\frac1{b_i}\int_0^1\ell_i(\theta)
                              \Nvec_\Gamma^{h}(\Y_\Gamma(\theta))\dt\theta,
 \label{eq:Cbar}
\end{align}
\end{subequations}
\begin{remark}[Exact computation of the averages]\label{rem:average-coefficients}
Since $\Nvec^h$ is quadratic in $\Y$ and $\Nvec_\Gamma^h$ is linear in
$\Y_\Gamma$, the weighted integrands along \eqref{eq:stage-path} have
degrees at most $3q-1$ and $2q-1$ in $\theta$. Thus $\lceil3q/2\rceil$
Gauss--Legendre points suffice for \eqref{eq:Nbar} and $q$ for
\eqref{eq:Cbar}. Indeed, substituting \eqref{eq:stage-path} into the boundary
average \eqref{eq:Cbar} gives
\begin{equation}\label{eq:boundary-symplectic-average}
 \overline{\Nvec}_\Gamma^{m,i}
 =\Nvec_\Gamma^h(\X_\Gamma^m)+\tau\sum_j
    \widehat a_{ij}\Nvec_\Gamma^h(\delta\X_\Gamma^{m,j}),\qquad
 \widehat a_{ij}:=\frac1{b_i}\int_0^1\ell_i(\theta)
   \left(\int_0^\theta\ell_j(\xi)\dt\xi\right)\dt\theta.
\end{equation}
The coefficients $\hat{a}_{ij}$ satisfy the symplectic condition
$b_i\widehat a_{ij}+b_j\widehat a_{ji}=b_i b_j$, see
Lemma~\ref{lem:rk-average-relation}(i).
\end{remark}

\begin{lemma}[Discrete volume and wetted-area variations]\label{lem:discrete-volume-variation}

Assume that $\Y(\theta) \in \mathbb X^m$ is continuously differentiable with respect to
$\theta$. Then
\begin{subequations}
\begin{align}
 \frac{\mathrm d}{\mathrm d\theta}|\Omega^h(\Y)|
 &=(\Nvec^h(\Y),\partial_\theta\Y)_{S^m},
 \label{eq:volume-transport}\\
 \frac{\mathrm d}{\mathrm d\theta}|S_1^h(\Y)|
 &=(\Nvec_\Gamma^h(\Y_\Gamma),\partial_\theta\Y_\Gamma)_{\Gamma^m}.
 \label{eq:wetted-area-variation}
\end{align}
\end{subequations}
\end{lemma}
\begin{proof}
For $K\in\mathcal T^m$, write $\widehat{\mathbf Y}=\mathbf Y\circ F_K^m$
 and let $\partial_i=\partial/\partial\eta_i$, where $(\eta_1,\eta_2)$ are 
 Cartesian coordinates on the reference triangle $\widehat K\subset\mathbb 
 R^2$. By \eqref{eq:discrete-N}, $\Nvec^h(\Y)\dt S^m$ pulls back to
$(\partial_1\widehat\Y\times\partial_2\widehat\Y)\dt\eta_1\dt \eta_2$.
Thus, on every element $K$
\[
 \begin{aligned}
 \frac{\dt}{\dt \theta }(\Y,\Nvec^h(\Y))_K
 &=\int_{\widehat K}\!
   \bigl[\partial_\theta\widehat\Y\cdot(\partial_1\widehat\Y\times\partial_2\widehat\Y)
   +\widehat\Y\cdot(\partial_1\partial_\theta\widehat\Y\times\partial_2\widehat\Y
                    +\partial_1\widehat\Y\times\partial_2\partial_\theta\widehat\Y)\bigr]\dt\eta_1\dt \eta_2\\
 &=3(\partial_\theta\Y,\Nvec^h(\Y))_K
   +\int_{\widehat K}\!\Big\{
      \partial_1\big[(\widehat\Y\times\partial_\theta\widehat\Y)\cdot\partial_2\widehat\Y\big]
     -\partial_2\big[(\widehat\Y\times\partial_\theta\widehat\Y)\cdot\partial_1\widehat\Y\big]
     \Big\}\dt\eta_1\dt \eta_2\\
 &=3(\partial_\theta\Y,\Nvec^h(\Y))_K
   +\int_{\partial K}\Y\cdot
     (\partial_\theta\Y\times\partial_{\boldsymbol\tau_{\partial K}}\Y)\dt\ell.
 \end{aligned}
\]
For the second equality, we use the product rule,
$(\boldsymbol a\times\boldsymbol b)\cdot\boldsymbol c
=-(\boldsymbol c\times\boldsymbol b)\cdot\boldsymbol a$, and
$\partial_1\partial_2\widehat\Y=\partial_2\partial_1\widehat\Y$.
For the last equality, we apply Green's formula on $\widehat K$ and use
$F_K^m$ to write the boundary integral on $\partial K$.
When we sum over $K$, the interior edge terms cancel by continuity and opposite
orientations. Hence 
\[
 \frac{\mathrm d}{\mathrm d\theta}|\Omega^h(\Y)|
 =(\Nvec^h(\Y),\partial_\theta\Y)_{S^m}
 +\frac13\int_{\Gamma^m}\Y_\Gamma\cdot
   \bigl(\partial_\theta\Y_\Gamma\times
         \partial_{\boldsymbol\tau_\Gamma^m}\Y_\Gamma\bigr)\dt\Gamma^m.
\]
By \eqref{eq:fe-spaces}, $\Y_\Gamma$ and both of its derivatives in the
boundary integral lie in the substrate plane, so $\Y_\Gamma\cdot
   \bigl(\partial_\theta\Y_\Gamma\times
         \partial_{\boldsymbol\tau_\Gamma^m}\Y_\Gamma\bigr)=0$, which yields \eqref{eq:volume-transport} .

For (3.11b), we first establish that the boundary pairing $\left(\Nvec_{\Gamma}(\cdot), \cdot \right)_{\Gamma^m}$ 
is symmetric. For $\boldsymbol v,\boldsymbol w\in\mathbb X^m$, \eqref{eq:discrete-N},
edgewise integration by parts, and $(\boldsymbol a\times\boldsymbol b)\cdot\boldsymbol c
=-(\boldsymbol c\times\boldsymbol b)\cdot\boldsymbol a$ give
\begin{align}
 (\Nvec_\Gamma^h(\boldsymbol v_\Gamma),\boldsymbol w_\Gamma)_{\Gamma^m}
 &=\int_{\Gamma^m}
  (\partial_{\boldsymbol\tau_\Gamma^m}\boldsymbol v_\Gamma\times\evec)
   \cdot\boldsymbol w_\Gamma\dt\Gamma^m \notag\\
 &=-\int_{\Gamma^m}(\boldsymbol v_\Gamma\times\evec)
   \cdot\partial_{\boldsymbol\tau_\Gamma^m}\boldsymbol w_\Gamma\dt\Gamma^m \notag\\
 &=\int_{\Gamma^m}
  (\partial_{\boldsymbol\tau_\Gamma^m}\boldsymbol w_\Gamma\times\evec)
   \cdot\boldsymbol v_\Gamma\dt\Gamma^m
   =(\Nvec_\Gamma^h(\boldsymbol w_\Gamma),\boldsymbol v_\Gamma)_{\Gamma^m}.
 \label{eq:appendix-boundary-symmetry}
\end{align}

Differentiating the wetted-area integral in \eqref{eq:film-volume} and
using the linearity of $\Nvec_\Gamma^h$ gives
\[
\begin{aligned}
 \frac{\mathrm d}{\mathrm d\theta}|S_1^h(\Y)|=\tfrac12(\Nvec_\Gamma^h(\partial_\theta\Y_\Gamma),\Y_\Gamma)_{\Gamma^m}
  +\tfrac12(\Nvec_\Gamma^h(\Y_\Gamma),\partial_\theta\Y_\Gamma)_{\Gamma^m}=(\Nvec_\Gamma^h(\Y_\Gamma),\partial_\theta\Y_\Gamma)_{\Gamma^m},
\end{aligned}
\]
where the last equality follows from \eqref{eq:appendix-boundary-symmetry}.
\end{proof}

In the following, we discretize the weak formulation \eqref{eq:conformal-weak} using the
Runge-Kutta collocation method \eqref{eq:stage-update} and the averaged normal--Jacobian
vectors \eqref{eq:stage-averages}.
The surface average \eqref{eq:Nbar} yields exact volume conservation,
while the boundary average \eqref{eq:Cbar}, together with algebraic
stability, yields energy dissipation.

\subsection{The fully discrete scheme and its properties}
We assume exact spatial integration throughout this subsection.
The fully discrete approximation of \eqref{eq:conformal-weak} reads as
follows. For $m=0,\ldots,N_T-1$, given $S^m$ and $\X^m=\Id_{S^m}$,
find the stage velocities and mean curvatures
$(\delta\X^{m,i},\mathcal H^{m,i})\in\mathbb X^m\times\mathbb V^m$,
$i=1,\ldots,q$, such that
\begin{subequations}\label{eq:rk-scheme}
\begin{align}
 &(\overline{\Nvec}^{m,i}\cdot\delta\X^{m,i},\phi_i^h)_{S^m}
 +(\mgrad \mathcal H^{m,i},\mgrad\phi_i^h)_{S^m}=0,
 \label{eq:rk-scheme-1}\\
 &(\mathcal H^{m,i}\overline{\Nvec}^{m,i},\boldsymbol w_i^h)_{S^m}
 =(\mgrad\X^{m,i},\mgrad\boldsymbol w_i^h)_{S^m}
   -\sigma(\overline{\Nvec}_\Gamma^{m,i},\boldsymbol w_i^h)_{\Gamma^m}
 +\frac1\eta\left(
   \frac{\delta\X_\Gamma^{m,i}\cdot\Nvec_\Gamma^{m,i}}{j^{m,i}},
   \boldsymbol w_i^h\cdot\Nvec_\Gamma^{m,i}
             \right)_{\Gamma^m},
 \label{eq:rk-scheme-2}
\end{align}
\end{subequations}
for all $\phi_i^h\in\mathbb V^m$ and $\boldsymbol w_i^h\in\mathbb X^m$,
together with stage maps in \eqref{eq:stage-update} for $\X^{m,i}$.
Then, the step update in
\eqref{eq:stage-update}  gives $\X^{m+1}$. We set
\begin{equation}\label{eq:mesh-update}
 S^{m+1}=S^h(\X^{m+1}),\qquad
 \Gamma^{m+1}=\Gamma^h(\X^{m+1}),\qquad
 F_K^{m+1}=\X^{m+1}\circ F_K^m.
\end{equation}
And the next step starts from $\Id_{S^{m+1}}$ on the new reference surface $S^{m+1}$.

For an admissible update $\X^{m+1}$, write $\Omega^{m+1}=\Omega^h(\X^{m+1})$,
$S_1^{m+1}=S_1^h(\X^{m+1})$ and $W^{m+1}=W^h(\X^{m+1})$, with $W^m=W^h(\X^m)$.
In the following, we prove the nonlinear scheme conserves the volume and dissipates energy.
\begin{theorem}[Volume conservation and energy dissipation]\label{thm:discrete-volume}\label{thm:discrete-energy}
Suppose that $(\delta\X^{m,i},\mathcal H^{m,i})_{i=1}^q$ is a solution of
\eqref{eq:rk-scheme}. Assume that $j^{m,i}>0$  for every stage $i$ and  the endpoint map $\X^{m+1}$
is admissible. Then the film volume is conserved,
\begin{equation}\label{eq:volume-preserve}
 |\Omega^{m+1}|=|\Omega^m|.
\end{equation}
The discrete energy satisfies
\begin{equation}
\begin{aligned}[b]
 W^{m+1}-W^m
 &\le-\tau\sum_i b_i\left[
   \|\mgrad\mathcal H^{m,i}\|_{S^m}^2
   +\frac1\eta\int_{\Gamma^m}
       \frac{(\delta\X_\Gamma^{m,i}\cdot\Nvec_\Gamma^{m,i})^2}{j^{m,i}}\dt\Gamma^m\right]\\
 &\quad-\frac{\tau^2}{2}\sum_{i,j}\mathsf M_{ij}
   (\mgrad\delta\X^{m,i},\mgrad\delta\X^{m,j})_{S^m}.
\end{aligned}
\label{eq:discrete-energy-estimate}
\end{equation}
If the Runge--Kutta collocation method is algebraically stable, then
$W^{m+1}\le W^m$.
\end{theorem}
\begin{proof}
\emph{Volume conservation.}
Integrating \eqref{eq:volume-transport} over $[0,1]$ along the path \eqref{eq:stage-path}
and using the average \eqref{eq:Nbar} gives
\begin{equation}\label{eq:volume-inc}
 |\Omega^{m+1}|-|\Omega^m|
 =\int_0^1(\Nvec^h(\Y),\partial_\theta\Y)_{S^m}\dt\theta
 =\tau\sum_i b_i(\overline{\Nvec}^{m,i},\delta\X^{m,i})_{S^m}.
\end{equation}
Taking $\phi_i^h=1$ in \eqref{eq:rk-scheme-1} makes each term in the sum
vanish, which gives \eqref{eq:volume-preserve}.

\emph{Energy dissipation.}
By the definition of the discrete energy, $W^{m+1}-W^m
 =|S^{m+1}|-|S^m|-\sigma\bigl(|S_1^{m+1}|-|S_1^m|\bigr)
$. We therefore estimate the change in surface area and the change in wetted area respectively.

For the surface area, we have the following estimate for the Jacobian of any $\boldsymbol v\in\mathbb X^m$ (cf.~\cite[Lemma~55]{BGN2020})
\begin{equation}\label{eq:pointwise-normal-bound}
 J^h(\boldsymbol{v}) = |\Nvec^h(\boldsymbol v)|
 =|\partial_{\boldsymbol t_1^m}\boldsymbol v
       \times\partial_{\boldsymbol t_2^m}\boldsymbol v|
 \le\frac12(|\partial_{\boldsymbol t_1^m}\boldsymbol v|^2
    +|\partial_{\boldsymbol t_2^m}\boldsymbol v|^2)
 =\frac12 |\mgrad\boldsymbol v|^2.
\end{equation}
Equality holds for $\boldsymbol v=\X^m=\Id_{S^m}$, with $J^h(\X^m)=1$.
Applying \eqref{eq:pointwise-normal-bound} to $\X^{m+1}$, we obtain
\begin{equation}
\begin{aligned}[b]
 |S^{m+1}|-|S^m|
 &=\int_{S^m}\bigl(J^h(\X^{m+1})-1\bigr)\dt S^m\\
 &\le\frac12\bigl(\|\mgrad\X^{m+1}\|_{S^m}^2
                   -\|\mgrad\X^m\|_{S^m}^2\bigr)\\
 &=\tau\sum_i b_i(\mgrad\X^{m,i},\mgrad\delta\X^{m,i})_{S^m}-\frac{\tau^2}{2}\sum_{i,j}\mathsf M_{ij}
       (\mgrad\delta\X^{m,i},\mgrad\delta\X^{m,j})_{S^m}.
\end{aligned}
\label{eq:surface-area-increment}
\end{equation}
The last equality follows by applying the Runge--Kutta quadratic
identity~\cite[Section~IV.12]{HairerWanner1996} to \eqref{eq:stage-update}.

For the wetted area, we integrate \eqref{eq:wetted-area-variation} along
\eqref{eq:stage-path} and use \eqref{eq:Cbar} to obtain
\begin{equation}
\begin{aligned}[b]
 |S_1^{m+1}|-|S_1^m| =\int_0^1(\Nvec_\Gamma^h(\Y_\Gamma),\partial_\theta\Y_\Gamma)_{\Gamma^m}\dt\theta
   =\tau\sum_i b_i(\overline{\Nvec}_\Gamma^{m,i},\delta\X_\Gamma^{m,i})_{\Gamma^m}.
\end{aligned}
\label{eq:wet-inc}
\end{equation}

Then we test the scheme \eqref{eq:rk-scheme} for each stage $i$. Taking $\phi_i^h=\mathcal H^{m,i}$ in
\eqref{eq:rk-scheme-1} and $\boldsymbol w_i^h=-\delta\X^{m,i}$ in
\eqref{eq:rk-scheme-2}, and combining them together gives
\begin{equation}
\begin{aligned}[b]
 (\mgrad\X^{m,i},\mgrad\delta\X^{m,i})_{S^m}
   -\sigma(\overline{\Nvec}_\Gamma^{m,i},
           \delta\X_\Gamma^{m,i})_{\Gamma^m}
 &=-\|\mgrad\mathcal H^{m,i}\|_{S^m}^2-\frac1\eta\int_{\Gamma^m}
       \frac{(\delta\X_\Gamma^{m,i}\cdot\Nvec_\Gamma^{m,i})^2}{j^{m,i}}\dt\Gamma^m.
\end{aligned}
\label{eq:stage-energy-identity}
\end{equation}
Multiplying \eqref{eq:stage-energy-identity} by $\tau b_i$, summing over $i$,
and using \eqref{eq:surface-area-increment} and \eqref{eq:wet-inc} yields
\eqref{eq:discrete-energy-estimate}. For an algebraically stable method,
$\mathsf M\succeq0$, so $\sum_{i,j}\mathsf M_{ij}
   (\mgrad\delta\X^{m,i},\mgrad\delta\X^{m,j})_{S^m}$
is nonnegative. Hence
\begin{equation*}
   W^{m+1}-W^m
 \le -\tau\sum_i b_i\left[
   \|\mgrad\mathcal H^{m,i}\|_{S^m}^2
   +\frac1\eta\int_{\Gamma^m}
      \frac{(\delta\X_\Gamma^{m,i}\cdot\Nvec_\Gamma^{m,i})^2}{j^{m,i}}
      \dt\Gamma^m\right]\le0,
\end{equation*}
where the last inequality uses $b_i>0$, $\eta>0$, and $j^{m,i}>0$.
\end{proof}

\begin{remark}[Spatial quadrature]\label{rem:scope}
For spatial quadrature, we follow \cite[Section~3.1]{GNPZ2025} and we can similarly prove the volume conservation and energy dissipation with quadrature.
To retain the structure-preserving properties, we choose positive-weight
surface rules exact through degree $4k-2$ on reference triangles.
This integrates the terms coupling $\overline{\Nvec}^{m,i}$ in
\eqref{eq:rk-scheme} exactly and thus preserves \eqref{eq:volume-inc},
whose integrands have degree at most $3k-2$. Taking $\phi_i^h=1$ in
\eqref{eq:rk-scheme-1} therefore gives exact volume conservation
with spatial quadrature.

For energy dissipation, we additionally use boundary rules exact
through degree $2k-1$, so that \eqref{eq:wet-inc} remains exact.
Using the same positive-weight rules in both stage equations and
in evaluating the surface area preserves
\eqref{eq:surface-area-increment} and \eqref{eq:stage-energy-identity}.
Combining these relations gives the quadrature version of
\eqref{eq:discrete-energy-estimate}; cf.~\cite[Theorems~3.8 and~3.9]{GNPZ2025}.
 Details are omitted here.
\end{remark}

\subsection{Picard iteration}\label{sec:picard}
We propose a Picard solver for the nonlinear scheme \eqref{eq:rk-scheme}. We start the Picard iteration with the initial guess
$\delta\X^{m,i,(0)}=\boldsymbol0$ for all $i$, so $\Y^{(0)}\equiv\X^m$.

At iteration $\nu\ge0$, use the current stage velocities in \eqref{eq:stage-path}
to form $\Y^{(\nu)}$. With $\X^{m,i,(\nu)}=\Y^{(\nu)}(c_i)$, compute
\begin{equation}\label{eq:picard-geometry}
 \overline{\Nvec}^{m,i,(\nu)}
 :=\frac1{b_i}\int_0^1\ell_i(\theta)\Nvec^h(\Y^{(\nu)}(\theta))\dt\theta,
 \qquad
 \Nvec_\Gamma^{m,i,(\nu)}:=\Nvec_\Gamma^h(\X_\Gamma^{m,i,(\nu)}),
 \qquad j^{m,i,(\nu)}:=|\Nvec_\Gamma^{m,i,(\nu)}|.
\end{equation}
At each iteration, we assume $j^{m,i,(\nu)}>0$ on every edge of $\Gamma^m$
for all stages $i$.

Then at $\nu$-th iteration, we find $(\delta\X^{m,i,(\nu+1)},\mathcal H^{m,i,(\nu+1)})\in\mathbb X^m\times\mathbb V^m$
for $i=1,\ldots,q$ such that, for all
$\phi_i^h\in\mathbb V^m$ and $\boldsymbol w_i^h\in\mathbb X^m$,
\begingroup
\setlength{\thinmuskip}{1mu}
\setlength{\medmuskip}{1mu}
\setlength{\thickmuskip}{2mu}
\begin{subequations}\label{eq:picard-scheme}
\begin{align}
 &(\overline{\Nvec}^{m,i,(\nu)}\cdot\delta\X^{m,i,(\nu+1)},\phi_i^h)_{S^m}
 +(\mgrad\mathcal H^{m,i,(\nu+1)},\mgrad\phi_i^h)_{S^m}=0,
 \label{eq:picard-scheme-1}\\
 &(\mathcal H^{m,i,(\nu+1)}\overline{\Nvec}^{m,i,(\nu)},\boldsymbol w_i^h)_{S^m}
 =(\mgrad\X^{m,i,(\nu+1)},\mgrad\boldsymbol w_i^h)_{S^m}
 -\sigma(\overline{\Nvec}_\Gamma^{m,i,(\nu+1)},\boldsymbol w_i^h)_{\Gamma^m}
 +\frac1\eta\left(
 \frac{\delta\X_\Gamma^{m,i,(\nu+1)}\cdot\Nvec_\Gamma^{m,i,(\nu)}}
      {j^{m,i,(\nu)}},
 \boldsymbol w_i^h\cdot\Nvec_\Gamma^{m,i,(\nu)}
 \right)_{\Gamma^m},
 \label{eq:picard-scheme-2}
\end{align}
\end{subequations}
\endgroup
 with the stage update $\X^{m,i,(\nu+1)}=\X^m+\tau\sum_j a_{ij}\delta\X^{m,j,(\nu+1)}$. 
The boundary average in the Young term is also affine in the new velocities by \eqref{eq:boundary-symplectic-average}.
Thus each iteration requires one linear solve for all stages.

Then compute the trial endpoint $\Y^{(\nu+1)}(1)$ from the new velocities
by the endpoint update in \eqref{eq:stage-update}.
Stop when
\begin{equation}
 \max\left\{
   \max_i\|\X^{m,i,(\nu+1)}-\X^{m,i,(\nu)}\|_{\ell^\infty},
   \|\Y^{(\nu+1)}(1)-\Y^{(\nu)}(1)\|_{\ell^\infty}
 \right\}<\varepsilon,
\label{eq:picard-stopping}
\end{equation}
where $\varepsilon>0$ is a prescribed tolerance and
$\|\cdot\|_{\ell^\infty}$ denotes the maximum absolute nodal
coefficient over all components. When \eqref{eq:picard-stopping} holds, accept 
the new stage values and update the mesh by \eqref{eq:mesh-update}  with $\X^{m+1}=\Y^{(\nu+1)}(1)$.

\section{Energy-stable predictor--corrector Runge--Kutta methods}
\label{sec:energy-stable}

The structure-preserving scheme \eqref{eq:rk-scheme} requires solving a
coupled nonlinear system to convergence at each time step. 
By utilizing the predictor--corrector method, we can construct a predictor--corrector
scheme that requires only linear solves. The resulting scheme retains energy dissipation, although it generally does not conserve volume
exactly. We assume exact spatial integration throughout this section.

\subsection{The predictor--corrector scheme}\label{sec:pc}
Suppose we have calculated the high-order predictions $\widetilde\X^{m,i}\in\mathbb X^m$
of the stage maps and the corresponding predicted path $\widetilde\Y(\theta)$.
We define the predicted normal-Jacobian vectors and Jacobians by 
\begin{align}
 \widetilde{\Nvec}^{m,i}=\frac1{b_i}\int_0^1\ell_i(\theta)\Nvec^h(\widetilde\Y(\theta))\dt\theta,
 \qquad \widetilde{\Nvec}_\Gamma^{m,i}=\Nvec_\Gamma^h(\widetilde\X_\Gamma^{m,i}),\qquad
 \widetilde j^{m,i}=|\widetilde{\Nvec}_\Gamma^{m,i}|.
\end{align}
We assume $\widetilde j^{m,i}>0$ on every edge of $\Gamma^m$ for each $i$.
Then the corrector problem is formulated as follows.

\paragraph{Corrector}
 Find
$\delta\X^{m,i}\in\mathbb X^m$ and
$\mathcal H^{m,i}\in\mathbb V^m$, $i=1,\ldots,q$, such that
\begin{subequations}\label{eq:pc-corrector}
\begin{align}
 &(\widetilde{\Nvec}^{m,i}\cdot\delta\X^{m,i},\phi_i^h)_{S^m}
 +(\mgrad\mathcal H^{m,i},\mgrad\phi_i^h)_{S^m}=0,
 \label{eq:pc-corrector-1}\\
 &(\mathcal H^{m,i}\widetilde{\Nvec}^{m,i},\boldsymbol w_i^h)_{S^m}
 =(\mgrad\X^{m,i},\mgrad\boldsymbol w_i^h)_{S^m}
 -\sigma(\overline{\Nvec}_\Gamma^{m,i},\boldsymbol w_i^h)_{\Gamma^m}
 +\frac1\eta\left(
 \frac{\delta\X_\Gamma^{m,i}\cdot\widetilde{\Nvec}_\Gamma^{m,i}}
      {\widetilde j^{m,i}},
 \boldsymbol w_i^h\cdot\widetilde{\Nvec}_\Gamma^{m,i}
 \right)_{\Gamma^m},
 \label{eq:pc-corrector-2}
\end{align}
\end{subequations}
for all $\phi_i^h\in\mathbb V^m$ and $\boldsymbol w_i^h\in\mathbb X^m$.
Corrector \eqref{eq:pc-corrector} is solved together with the stage update for
$\X^{m,i}$ in \eqref{eq:stage-update}, which are coupled into a linear system.

Different predictors can be used to predict $\widetilde{\X}^{m,i}$. One option is high-order
extrapolation of the surface maps, but this may produce distorted
or inverted mesh elements. In this work, we use the following Picard predictor
\begin{algorithm}[htbp]
\caption{Picard predictor}
\label{alg:pc-predictor}
\begin{algorithmic}[1]
\Require Surface $S^m$, time step $\tau$, RK coefficients, and number of Picard prediction steps $N_{\mathrm p}\in\{1,2,\ldots\}$.
\State Set $\delta\X^{m,i,(0)}=\boldsymbol0$ for all $i$, so $\Y^{(0)}\equiv\X^m$.
\For{$\nu=0,\ldots,N_{\mathrm{p}}-1$}
  \State Evaluate \eqref{eq:picard-geometry} using $\Y^{(\nu)}$ and its stage values $\X^{m,i,(\nu)}$.
  \State Solve \eqref{eq:picard-scheme} with these coefficients, coupled with the stage update in \eqref{eq:stage-update}.
  \State Construct $\Y^{(\nu+1)}$ from the new velocities by \eqref{eq:stage-path}.
\EndFor
\Ensure Predicted path $\widetilde\Y=\Y^{(N_{\mathrm p})}$ and stage maps
        $\widetilde\X^{m,i}=\widetilde\Y(c_i)$, $i=1,\ldots,q$.
\end{algorithmic}
\end{algorithm}

  With this predictor, the corrector is one further Picard step.
Thus each time step uses $N_{\mathrm{p}}+1$ linear solves, giving a
finite Picard approximation of the nonlinear scheme. This method can 
be viewed as a type of iterated Runge--Kutta methods~\cite{Sommeijer1993}.
For $N_{\mathrm{p}}=0$, the predictions come from the constant path
$\Y^{(0)}\equiv\X^m$.

\begin{remark}[Expected temporal order]\label{rmk:pc-expected-order}
On a fixed spatial mesh, assume that the zero initial guess has a bounded
stage-velocity error and that each Picard iteration reduces this error by
a factor $O(\tau)$. After $N_p$ predictor iterations and one corrector,
the stage-velocity error is $O(\tau^{N_p+1})$. By \eqref{eq:stage-update}, the resulting
one-step perturbation is $O(\tau^{N_p+2})$. If the fully converged
scheme \eqref{eq:rk-scheme} has temporal order $r$ and is stable under these
perturbations, the global temporal error on a fixed time interval is
$O(\tau^{\min\{r,N_p+1\}})$. Thus we take $N_{\mathrm p}=r-1$ in the
numerical tests unless stated otherwise.
\end{remark}

\begin{theorem}[Energy dissipation]
\label{thm:pc-energy}
Let $(\delta\X^{m,i},\mathcal H^{m,i})_{i=1}^q$ solve \eqref{eq:pc-corrector}. Assume that the
endpoint map $\X^{m+1}$ is admissible and that $\eta>0$.
Then the discrete energy satisfies
\begin{equation}
\begin{aligned}[b]
 W^{m+1}-W^m
 &\le-\tau\sum_i b_i\left[
   \|\mgrad\mathcal H^{m,i}\|_{S^m}^2
   +\frac1\eta\int_{\Gamma^m}
       \frac{(\delta\X_\Gamma^{m,i}\cdot\widetilde{\Nvec}_\Gamma^{m,i})^2}{\widetilde j^{m,i}}\dt\Gamma^m\right]\\
 &\quad-\frac{\tau^2}{2}\sum_{i,j}\mathsf M_{ij}
   (\mgrad\delta\X^{m,i},\mgrad\delta\X^{m,j})_{S^m}.
\end{aligned}
\label{eq:pc-energy-estimate}
\end{equation}
If the Runge--Kutta collocation method is algebraically stable, then
$W^{m+1}\le W^m$.
\end{theorem}
\begin{proof}
We follow the energy argument in the proof of Theorem~\ref{thm:discrete-energy}.
Testing \eqref{eq:pc-corrector} with $\phi_i^h=\mathcal H^{m,i}$
and $\boldsymbol w_i^h=-\delta\X^{m,i}$ again cancels the surface
normal terms and yields
\begin{equation}
\begin{aligned}[b]
 (\mgrad\X^{m,i},\mgrad\delta\X^{m,i})_{S^m}
   -\sigma(\overline{\Nvec}_\Gamma^{m,i},
                              \delta\X_\Gamma^{m,i})_{\Gamma^m}=-\|\mgrad\mathcal H^{m,i}\|_{S^m}^2
   -\frac1\eta\int_{\Gamma^m}
       \frac{(\delta\X_\Gamma^{m,i}\cdot\widetilde{\Nvec}_\Gamma^{m,i})^2}{\widetilde j^{m,i}}\dt\Gamma^m.
\end{aligned}
\label{eq:pc-stage-energy}
\end{equation}
The surface-area estimate
\eqref{eq:surface-area-increment} and wetted-area identity
\eqref{eq:wet-inc} remain unchanged.
Combining these relations gives \eqref{eq:pc-energy-estimate}.
The conclusion $W^{m+1}\le W^m$ follows from algebraic stability
and positivity of $b_i$, $\eta$ and $\widetilde j^{m,i}$.
\end{proof}

\subsection{Well-posedness}\label{sec:pc-solvability}
We prove the well-posedness of the corrector \eqref{eq:pc-corrector}.

\begin{lemma}[Boundary estimate]\label{lem:discrete-stokes}
For all $\boldsymbol v\in\mathbb X^m$,
\begin{equation}\label{eq:appendix-boundary-bound}
 \left|(\Nvec_\Gamma^h(\boldsymbol v_\Gamma),
                    \boldsymbol v_\Gamma)_{\Gamma^m}\right|
 \le\|\mgrad\boldsymbol v\|_{S^m}^2.
\end{equation}
\end{lemma}
\begin{proof}
Set $\widehat{\boldsymbol v}=\boldsymbol v\circ F_K^m$ on reference
triangle $\widehat K$. On each element $K$,  pulling  boundary integral back to $\widehat{K}$ and
applying Green's formula gives
\begin{equation}
\begin{aligned}[b]
 (\partial_{\boldsymbol\tau_{\partial K}}\boldsymbol v\times\evec,
       \boldsymbol v)_{\partial K}
 &=\int_{\partial\widehat K}(\evec\times\widehat{\boldsymbol v})\cdot
       \bigl(\partial_1\widehat{\boldsymbol v}\dt\eta_1+
             \partial_2\widehat{\boldsymbol v}\dt\eta_2\bigr)\\
 &=\int_{\widehat K}\Bigl\{
       \partial_1\bigl[(\evec\times\widehat{\boldsymbol v})\cdot
                                  \partial_2\widehat{\boldsymbol v}\bigr]
      -\partial_2\bigl[(\evec\times\widehat{\boldsymbol v})\cdot
                                  \partial_1\widehat{\boldsymbol v}\bigr]
       \Bigr\}\dt\eta_1\dt\eta_2\\
 &=2\int_{\widehat K}\evec\cdot
       (\partial_1\widehat{\boldsymbol v}\times
        \partial_2\widehat{\boldsymbol v})\dt\eta_1\dt\eta_2
 =2(\Nvec^h(\boldsymbol v),\evec)_K.
\end{aligned}
\label{eq:appendix-element-stokes}
\end{equation}
On each interior edge, the two elements share the same trace of
$\boldsymbol v$. They induce opposite tangents along the edge, so the
tangential derivatives of this trace have opposite signs. Thus summing
\eqref{eq:appendix-element-stokes} over all elements cancels the interior
edge integrals and gives
\begin{equation}\label{eq:appendix-stokes}
 (\Nvec_\Gamma^h(\boldsymbol v_\Gamma),\boldsymbol v_\Gamma)_{\Gamma^m}
 =2(\Nvec^h(\boldsymbol v),\evec)_{S^m}.
\end{equation}
Thus \eqref{eq:appendix-stokes} and \eqref{eq:pointwise-normal-bound} give
\begin{equation}\label{eq:appendix-bound-proof}
 \left|(\Nvec_\Gamma^h(\boldsymbol v_\Gamma),
             \boldsymbol v_\Gamma)_{\Gamma^m}\right|
 =2\left|(\Nvec^h(\boldsymbol v),\evec)_{S^m}\right|
 \le2\int_{S^m}|\Nvec^h(\boldsymbol v)|\dt S^m
 \le\|\mgrad\boldsymbol v\|_{S^m}^2,
\end{equation}
which proves \eqref{eq:appendix-boundary-bound}\qedhere
\end{proof}

\begin{theorem}[Well-posedness]
\label{thm:pc-solvability}
Let $|\sigma|<1$ and $\eta>0$. Assume that the RK collocation method is
algebraically stable and that, for each stage $i=1,\ldots,q$,
\begin{enumerate}[label=(\roman*),ref=(\roman*),leftmargin=2.3em,
                  itemsep=0.3\baselineskip,topsep=0.3\baselineskip]
\item\label{cond:pc-geometry}
$\widetilde j^{m,i}>0$ on $\Gamma^m$;
\item\label{cond:pc-boundary}
for every nonzero $\boldsymbol a\in\mathbb R^3$
with $\boldsymbol a\cdot\evec=0$,
\begin{equation}
  \int_{\Gamma^m}
       \frac{(\boldsymbol a\cdot\widetilde{\Nvec}_\Gamma^{m,i})^2}{\widetilde j^{m,i}}\dt\Gamma^m>0;
\end{equation}

\item\label{cond:pc-surface}
 there exists $\boldsymbol w_i^h\in\mathbb X^m$
with $(\widetilde{\Nvec}^{m,i},\boldsymbol w_i^h)_{S^m}\ne0$.
\end{enumerate}
Then the corrector \eqref{eq:pc-corrector} has a unique solution for
every $\tau>0$.
\end{theorem}

\begin{proof}
Since \eqref{eq:pc-corrector} is a square linear system, it suffices
to show that its homogeneous problem has only the zero solution.
By \eqref{eq:stage-update} and \eqref{eq:boundary-symplectic-average},
a homogeneous solution
$(\boldsymbol\xi_i,\chi_i)_{i=1}^q\in(\mathbb X^m\times\mathbb V^m)^q$
satisfies, for all $\phi_i^h\in\mathbb V^m$ and
$\boldsymbol w_i^h\in\mathbb X^m$,
\begin{subequations}\label{eq:pc-homogeneous}
\begin{align}
 &(\widetilde{\Nvec}^{m,i}\cdot\boldsymbol\xi_i,\phi_i^h)_{S^m}
 +(\mgrad\chi_i,\mgrad\phi_i^h)_{S^m}=0,
 \label{eq:pc-homogeneous-1}\\
 &(\chi_i\widetilde{\Nvec}^{m,i},\boldsymbol w_i^h)_{S^m}
 =\tau\sum_j a_{ij}
      (\mgrad\boldsymbol\xi_j,\mgrad\boldsymbol w_i^h)_{S^m}
 -\sigma\tau\sum_j\widehat a_{ij}
      (\Nvec_\Gamma^h(\boldsymbol\xi_{j,\Gamma}),
                              \boldsymbol w_i^h)_{\Gamma^m}
 +\frac1\eta\left(
     \frac{\boldsymbol\xi_{i,\Gamma}\cdot
                         \widetilde{\Nvec}_\Gamma^{m,i}}
          {\widetilde j^{m,i}},
     \boldsymbol w_i^h\cdot\widetilde{\Nvec}_\Gamma^{m,i}
                                      \right)_{\Gamma^m}.
 \label{eq:pc-homogeneous-2}
\end{align}
\end{subequations}
Set $\boldsymbol\xi_b:=\sum_i b_i\boldsymbol\xi_i$.
Take $\phi_i^h=\chi_i$ and $\boldsymbol w_i^h=\boldsymbol\xi_i$
in \eqref{eq:pc-homogeneous}, cancel the normal-coupling terms,
and sum with weights $b_i$ to obtain
\begin{align}
 \sum_i b_i\left[
    \|\mgrad\chi_i\|_{S^m}^2
    +\frac1\eta\int_{\Gamma^m}
       \frac{(\boldsymbol\xi_{i,\Gamma}\cdot\widetilde{\Nvec}_\Gamma^{m,i})^2}
            {\widetilde j^{m,i}}\dt\Gamma^m\right]
 &=-\tau\sum_{i,j}b_i\left[
    a_{ij}(\mgrad\boldsymbol\xi_j,\mgrad\boldsymbol\xi_i)_{S^m}
    -\sigma\widehat a_{ij}
       (\Nvec_\Gamma^h(\boldsymbol\xi_{j,\Gamma}),
                         \boldsymbol\xi_{i,\Gamma})_{\Gamma^m}\right]\notag\\
 &=-\frac\tau2\left[
    \sum_{i,j}\mathsf M_{ij}
       (\mgrad\boldsymbol\xi_j,\mgrad\boldsymbol\xi_i)_{S^m}
    +\|\mgrad\boldsymbol\xi_b\|_{S^m}^2
    -\sigma(\Nvec_\Gamma^h(\boldsymbol\xi_{b,\Gamma}),
                            \boldsymbol\xi_{b,\Gamma})_{\Gamma^m}\right]\notag\\
 &\le-\frac\tau2\sum_{i,j}\mathsf M_{ij}
       (\mgrad\boldsymbol\xi_j,\mgrad\boldsymbol\xi_i)_{S^m}
      -\frac{\tau(1-|\sigma|)}2\|\mgrad\boldsymbol\xi_b\|_{S^m}^2\notag\\
 &\le-\frac\tau2\sum_{i,j}\mathsf M_{ij}
       (\mgrad\boldsymbol\xi_j,\mgrad\boldsymbol\xi_i)_{S^m}.
\label{eq:pc-homogeneous-energy}
\end{align}
For the second equality, we symmetrize in $i,j$, using
$b_i a_{ij}+b_j a_{ji}=\mathsf M_{ij}+b_i b_j$ for the surface term and
\eqref{eq:appendix-boundary-symmetry} together with
$b_i\widehat a_{ij}+b_j\widehat a_{ji}=b_i b_j$ from
\eqref{eq:average-symplectic-coefficients} for the boundary term.
The inequalities follow from \eqref{eq:appendix-boundary-bound}
and $|\sigma|<1$. Since $b_i>0$, $\widetilde j^{m,i}>0$ and
$\mathsf M\succeq0$, \eqref{eq:pc-homogeneous-energy} yields,
for $i=1,\ldots,q$,
\begin{equation}\label{eq:pc-stability-kernel}
 \mgrad\chi_i=\boldsymbol0 \quad\text{on }S^m,\qquad
 \sum_j\mathsf M_{ij}\mgrad\boldsymbol\xi_j=\boldsymbol0
 \quad\text{on }S^m,\qquad
 \boldsymbol\xi_{i,\Gamma}\cdot\widetilde{\Nvec}_\Gamma^{m,i}=0
 \quad\text{on }\Gamma^m.
\end{equation}
For the second identity, write $\mathsf M=\mathsf L^T\mathsf L$.
Equation~\eqref{eq:pc-homogeneous-energy} gives
$\|\sum_j \mathsf L_{kj}\mgrad\boldsymbol\xi_j\|_{S^m}^2=0$ for each $k$,
hence $\sum_j \mathsf
L_{kj}\mgrad\boldsymbol\xi_j=\boldsymbol0$. Multiplying these identities by $\mathsf L^T$ yields
$\sum_j\mathsf M_{ij}\mgrad\boldsymbol\xi_j=\boldsymbol0$.

Using \eqref{eq:pc-collocation-average-difference}, the second identity in
\eqref{eq:pc-stability-kernel} yields, on each element of $S^m$,
\begin{equation}\label{eq:pc-coefficient-kernel}
 \sum_j(a_{ij}-\widehat a_{ij})\mgrad\boldsymbol\xi_j
 =\frac1{2b_i}\sum_j\mathsf M_{ij}\mgrad\boldsymbol\xi_j
 =\boldsymbol0.
\end{equation}
Thus $ \sum_j(a_{ij}-\widehat a_{ij})\partial_{\boldsymbol{\tau}_{\Gamma}^m}\boldsymbol\xi_j = 
 \sum_j(a_{ij}-\widehat a_{ij})\mgrad\boldsymbol\xi_j \cdot \boldsymbol{\tau}_{\Gamma}^m = 
 \boldsymbol 0$. Then, for the boundary term,
\begin{equation}
 \sum_j\widehat a_{ij}\Nvec_\Gamma^h(\boldsymbol\xi_{j,\Gamma})
 =\left(\sum_j\widehat a_{ij}
      \partial_{\boldsymbol\tau_\Gamma^m}\boldsymbol\xi_{j,\Gamma}\right)
      \times\evec
 =\left(\sum_j a_{ij}
      \partial_{\boldsymbol\tau_\Gamma^m}\boldsymbol\xi_{j,\Gamma}\right)
      \times\evec
 =\sum_j a_{ij}\Nvec_\Gamma^h(\boldsymbol\xi_{j,\Gamma}).
 \label{eq:pc-boundary-reduction}
\end{equation}

By Lemma~\ref{lem:rk-average-relation}(ii), there is a positive diagonal
matrix $\mathsf D=\operatorname{diag}(d_1,\ldots,d_q)$ and $\delta>0$
such that
$\mathsf D\mathsf A+\mathsf A^T\mathsf D\succeq\delta\boldsymbol I$ for algebraically stable methods used here.
Take $\phi_i^h=\chi_i$ and $\boldsymbol w_i^h=\boldsymbol\xi_i$
in \eqref{eq:pc-homogeneous}, cancel the normal-coupling terms,
and sum with weights $d_i$.
The curvature-gradient and contact-line dissipation terms vanish by
\eqref{eq:pc-stability-kernel}. By (4.14), we replace $\widehat 
a_{ij}$ by $a_{ij}$ in the sum defining the boundary Young term.
 Hence
\begin{equation}
\begin{aligned}[b]
 0&=\tau\sum_{i,j}d_i a_{ij}\left[
       (\mgrad\boldsymbol\xi_j,\mgrad\boldsymbol\xi_i)_{S^m}
       -\sigma(\Nvec_\Gamma^h(\boldsymbol\xi_{j,\Gamma}),
                               \boldsymbol\xi_{i,\Gamma})_{\Gamma^m}\right]\\
 &\ge\frac{\tau\delta}{2}\sum_i\left[
       \|\mgrad\boldsymbol\xi_i\|_{S^m}^2
       -\sigma(\Nvec_\Gamma^h(\boldsymbol\xi_{i,\Gamma}),
                               \boldsymbol\xi_{i,\Gamma})_{\Gamma^m}\right]\\
 &\ge\frac{\tau\delta(1-|\sigma|)}2
                    \sum_i\|\mgrad\boldsymbol\xi_i\|_{S^m}^2
 \ge0.
\end{aligned}
\label{eq:pc-coercivity}
\end{equation}
For the first inequality, use \eqref{eq:appendix-boundary-symmetry}
to replace $d_i a_{ij}$ by $\tfrac12(d_i a_{ij}+d_j a_{ji})$, then apply
$\mathsf D\mathsf A+\mathsf A^T\mathsf D\succeq\delta\boldsymbol I$ and $|\sigma|<1$.
The second inequality follows from \eqref{eq:appendix-boundary-bound}.

By \eqref{eq:pc-coercivity} and \eqref{eq:pc-stability-kernel},
$\mgrad\boldsymbol\xi_i=\boldsymbol 0$ and $\mgrad\chi_i=\boldsymbol 0$
on $S^m$. Since $S^m$ is connected, there exist
$\boldsymbol \alpha_i\in\mathbb R^3$ and $\alpha_i\in\mathbb R$ such that
$\boldsymbol\xi_i\equiv\boldsymbol \alpha_i$ and $\chi_i\equiv\alpha_i$ on $S^m$.
 Moreover, noting $\boldsymbol \alpha_i\cdot\evec=0$ and
\eqref{eq:pc-stability-kernel} gives
\begin{equation}\label{eq:pc-zero-constant-vector}
 \int_{\Gamma^m}
 \frac{(\boldsymbol \alpha_i\cdot\widetilde{\Nvec}_\Gamma^{m,i})^2}
      {\widetilde j^{m,i}}\dt\Gamma^m=0.
\end{equation}
Assumption~\ref{cond:pc-boundary} therefore means
$\boldsymbol \alpha_i=\boldsymbol0$ for all $i$. Thus
\eqref{eq:pc-homogeneous-2} reduces to
\begin{equation}\label{eq:pc-zero-curvature}
 \alpha_i(\widetilde{\Nvec}^{m,i},\boldsymbol w_i^h)_{S^m}=0,
 \qquad\forall\,\boldsymbol w_i^h\in\mathbb X^m.
\end{equation}
By assumption~\ref{cond:pc-surface}, the test function can be chosen so that the inner product in 
\eqref{eq:pc-zero-curvature} is nonzero. Hence $\alpha_i=0$.
Thus the homogeneous system has only the zero solution,
proving the well-posedness.
\end{proof}

\begin{remark}[Predictor and Picard steps]\label{rem:pc-step-solvability}
An analogous argument establishes the well-posedness of each Picard
step \eqref{eq:picard-scheme} and each predictor step in
Algorithm~\ref{alg:pc-predictor}, under the corresponding assumptions.
\end{remark}

\begin{remark}[Spatial quadrature]\label{rem:pc-quadrature}
We can also prove unique solvability of the corrector with spatial
quadrature under the corresponding discrete assumptions. For $\mathbb P^k$
elements, it suffices to use the same positive-weight rules at all stages,
with quadrature degrees at least $2k-2$ on $S^m$ and $2k-1$ on
$\Gamma^m$. These rules preserve the boundary symmetry
\eqref{eq:appendix-boundary-symmetry} and the estimate
\eqref{eq:appendix-boundary-bound}. We omit the details.
\end{remark}

As a by-product, \ref{app:bao-zhao-solvability} uses the boundary estimate
\eqref{eq:appendix-boundary-bound} to extend
the well-posedness in \cite[Theorem~3.1]{BZ2023} to all
$\sigma\in(-1,1)$ under the same geometric assumptions. The original
theorem assumes $\sigma=0$.

\section{Numerical experiments}\label{sec:numerics}
We present numerical experiments for three-dimensional solid-state dewetting
to compare the accuracy and structure-preserving properties of the nonlinear
scheme \eqref{eq:rk-scheme} and its predictor--corrector counterpart
\eqref{eq:pc-corrector}.

\subsection{Computational setup and diagnostics}\label{sec:computational-setup}
\label{sec:rk-methods}
We use the one- and two-stage Gauss--Legendre methods and the two-
and three-stage Radau IIA methods, with coefficients from
\cite{HairerWanner1996}. For the nonlinear scheme \eqref{eq:rk-scheme},
we denote these methods by Gauss2, Gauss4, Radau3, and Radau5,
respectively; the numbers indicate their classical orders.
Their predictor--corrector counterparts \eqref{eq:pc-corrector},
using Algorithm~\ref{alg:pc-predictor} as predictor, are denoted by PC-Gauss2,
PC-Gauss4, PC-Radau3, and PC-Radau5. All four RK methods are
algebraically stable. For $\mathbb P^k$
elements, we use spatial quadrature of degree $4k$ on both surface
triangles and boundary edges.

\label{sec:nonlinear-solvers}
The schemes are implemented in Firedrake \cite{FiredrakeSolvers}.
We solve the nonlinear system \eqref{eq:rk-scheme} by the Picard
iteration in Section~\ref{sec:picard} or Firedrake's built-in Newton
solver, using the stopping criterion \eqref{eq:picard-stopping}
with $\varepsilon=10^{-8}$. For the predictor--corrector scheme
\eqref{eq:pc-corrector} based on an order-$r$ RK method, we use
$N_{\mathrm{p}}=r-1$ prediction iterations and one corrector solve
unless otherwise specified, giving $r$ linear solves per time step.
This choice is validated in Examples~2 and~3, where the expected
orders of the underlying RK methods are recovered under coupled
space--time refinement.

In the convergence tests, for two film surfaces $S$ and $\widetilde S$ with contact lines on
the flat substrate $\{x_3=0\}$, we use the symmetrized mean error,
obtained by averaging the two directed area-averaged closest-point
distances of \cite{ZAF2026},
\begin{equation}\label{eq:mean-distance}
 d(S,\widetilde S)=\frac12\left[
 \frac1{|S|}\int_S\operatorname{dist}(\boldsymbol x,\widetilde S)\dt S+
 \frac1{|\widetilde S|}\int_{\widetilde S}\operatorname{dist}(\boldsymbol x,S)\dt\widetilde S
 \right],
\end{equation}
where $\operatorname{dist}(\boldsymbol x,S)=
\inf_{\boldsymbol y\in S}|\boldsymbol x-\boldsymbol y|$.
At a fixed time $T$, let $S_\ell(T)$ be the numerical surface computed
with mesh size $h_\ell$ and time step $\tau_\ell$. Define the error
and observed order by
\begin{equation}\label{eq:joint-error}
 e_\ell(T)=d\bigl(S_\ell(T),S_{\ell+1}(T)\bigr),
 \qquad
 p_{\tau,\ell}(T)=\frac{\log\bigl(e_{\ell-1}(T)/e_\ell(T)\bigr)}
 {\log(\tau_{\ell-1}/\tau_\ell)},\quad \ell\ge1.
\end{equation}
Below, we write $e(T)$ and $p_\tau(T)$ for $e_\ell(T)$ and
$p_{\tau,\ell}(T)$, respectively. The orders are measured with respect to
$\tau_\ell$ along the prescribed
coupled refinement path $(h_\ell,\tau_\ell)$.

In the evolution tests, we monitor the discrete energy $W^m$, the relative volume error $e_V^m$,
and the mesh ratio $\mathcal R^m$, defined by
\begin{equation}\label{eq:numerical-diagnostics}
 e_V^m=\frac{\bigl||\Omega^m|-|\Omega^0|\bigr|}{|\Omega^0|},
 \qquad
 \mathcal R^m=\max_{K\in\mathcal T^m}\frac{R_K}{r_K}.
\end{equation}
Here $R_K$ and $r_K$ are the circumradius and inradius of the triangle
formed by the corner nodes of $K$. We evaluate $W^m$ using the spatial
quadrature of the scheme. In the following numerical tests,
 we set $\sigma=-1/2$ and $\eta=100$ unless otherwise stated.

\subsection{Convergence tests}\label{sec:temporal-convergence}
We examine the convergence of \eqref{eq:rk-scheme} and
\eqref{eq:pc-corrector} under simultaneous refinement of the spatial
mesh and time step. The initial surface is the upper half-ellipsoid
\begin{equation}\label{eq:initial-ellipsoid}
 S(0)=\left\{\boldsymbol x\in\R^3:
  \frac{x_1^2}{(3/2)^2}+x_2^2+x_3^2=1,\quad x_3\ge0\right\}.
\end{equation}
We use $\mathbb P^1$ elements and compute the errors at $T=0.1$ and
$0.2$. To construct the spatial meshes, we start with the upper four
faces of a regular octahedron inscribed in the unit sphere. We subdivide
each triangle into four at its edge midpoints, project the vertices
radially onto the unit hemisphere, and scale the first coordinate by
$3/2$. Let $h_\ell$ be the maximum edge length before projection at
level $\ell$. Then $h_\ell=h_0/2^\ell$, with $h_0=\sqrt2$.

For a method of classical order $r$, we take
\begin{equation}\label{eq:time-refinement}
 \tau_\ell=\tau_0\left(\frac{h_\ell}{h_0}\right)^{2/r},\qquad
 \tau_0=0.01,\quad \ell=0,\ldots,6,
\end{equation}
This choice balances the expected errors $O(\tau^r)$ in time and
$O(h^2)$ in space.
Errors and orders are computed from successive levels using
\eqref{eq:joint-error}. We shorten the final step if needed to reach \(T\) exactly.

\begin{table}[!htbp]
\small
\centering
\setlength{\tabcolsep}{4pt}
\begin{tabular}{cc*{4}{cc}}
\toprule
\raisebox{-1.5ex}[0pt][0pt]{$h_\ell$} & \raisebox{-1.5ex}[0pt][0pt]{$\tau_\ell$} & \multicolumn{2}{c}{Gauss2} & \multicolumn{2}{c}{Radau3} & \multicolumn{2}{c}{Gauss4} & \multicolumn{2}{c}{Radau5}\\
\cmidrule(lr){3-4}\cmidrule(lr){5-6}\cmidrule(lr){7-8}\cmidrule(lr){9-10}
& & $e$ & $p_\tau$ & $e$ & $p_\tau$ & $e$ & $p_\tau$ & $e$ & $p_\tau$\\
\midrule
\multicolumn{10}{c}{$T=0.1$}\\
\midrule
$h_0$ & $\tau_0$ & $2.126\mathrm{e}{-1}$ & --- & $2.126\mathrm{e}{-1}$ & --- & $2.124\mathrm{e}{-1}$ & --- & $2.126\mathrm{e}{-1}$ & ---\\
$h_0/2^{1}$ & $\tau_0/2^{2/r}$ & $8.929\mathrm{e}{-2}$ & 1.25 & $8.929\mathrm{e}{-2}$ & 1.88 & $8.933\mathrm{e}{-2}$ & 2.50 & $8.932\mathrm{e}{-2}$ & 3.13\\
$h_0/2^{2}$ & $\tau_0/2^{4/r}$ & $2.562\mathrm{e}{-2}$ & 1.80 & $2.567\mathrm{e}{-2}$ & 2.70 & $2.601\mathrm{e}{-2}$ & 3.56 & $2.573\mathrm{e}{-2}$ & 4.49\\
$h_0/2^{3}$ & $\tau_0/2^{6/r}$ & $6.753\mathrm{e}{-3}$ & 1.92 & $6.806\mathrm{e}{-3}$ & 2.87 & $6.985\mathrm{e}{-3}$ & 3.79 & $6.858\mathrm{e}{-3}$ & 4.77\\
$h_0/2^{4}$ & $\tau_0/2^{8/r}$ & $1.724\mathrm{e}{-3}$ & 1.97 & $1.754\mathrm{e}{-3}$ & 2.93 & $1.790\mathrm{e}{-3}$ & 3.93 & $1.769\mathrm{e}{-3}$ & 4.89\\
$h_0/2^{5}$ & $\tau_0/2^{10/r}$ & $4.383\mathrm{e}{-4}$ & 1.98 & $4.464\mathrm{e}{-4}$ & 2.96 & $4.507\mathrm{e}{-4}$ & 3.98 & $4.484\mathrm{e}{-4}$ & 4.95\\
\midrule
\multicolumn{10}{c}{$T=0.2$}\\
\midrule
$h_0$ & $\tau_0$ & $2.123\mathrm{e}{-1}$ & --- & $2.123\mathrm{e}{-1}$ & --- & $2.121\mathrm{e}{-1}$ & --- & $2.123\mathrm{e}{-1}$ & ---\\
$h_0/2^{1}$ & $\tau_0/2^{2/r}$ & $8.764\mathrm{e}{-2}$ & 1.28 & $8.773\mathrm{e}{-2}$ & 1.91 & $8.851\mathrm{e}{-2}$ & 2.52 & $8.805\mathrm{e}{-2}$ & 3.17\\
$h_0/2^{2}$ & $\tau_0/2^{4/r}$ & $2.476\mathrm{e}{-2}$ & 1.82 & $2.492\mathrm{e}{-2}$ & 2.72 & $2.528\mathrm{e}{-2}$ & 3.62 & $2.509\mathrm{e}{-2}$ & 4.53\\
$h_0/2^{3}$ & $\tau_0/2^{6/r}$ & $6.525\mathrm{e}{-3}$ & 1.92 & $6.590\mathrm{e}{-3}$ & 2.88 & $6.738\mathrm{e}{-3}$ & 3.81 & $6.621\mathrm{e}{-3}$ & 4.81\\
$h_0/2^{4}$ & $\tau_0/2^{8/r}$ & $1.665\mathrm{e}{-3}$ & 1.97 & $1.685\mathrm{e}{-3}$ & 2.95 & $1.725\mathrm{e}{-3}$ & 3.93 & $1.694\mathrm{e}{-3}$ & 4.92\\
$h_0/2^{5}$ & $\tau_0/2^{10/r}$ & $4.199\mathrm{e}{-4}$ & 1.99 & $4.279\mathrm{e}{-4}$ & 2.97 & $4.342\mathrm{e}{-4}$ & 3.98 & $4.302\mathrm{e}{-4}$ & 4.94\\
\bottomrule
\end{tabular}
\caption{Errors $e$ and observed orders $p_\tau$ for the nonlinear scheme \eqref{eq:rk-scheme} under \eqref{eq:time-refinement}. The expected rates are $O(\tau^r)$ with $r=2,3,4,5$ for Gauss2, Radau3, Gauss4, and Radau5, respectively.}
\label{tab:p1-time-convergence}
\end{table}

\paragraph{Example 1: Convergence of the nonlinear scheme}
We solve the nonlinear scheme \eqref{eq:rk-scheme} by Picard iteration
for Gauss2, Radau3, Gauss4, and Radau5, using the refinement path
\eqref{eq:time-refinement}.

Table~\ref{tab:p1-time-convergence} reports the successive-refinement
errors at both times $T=0.1$ and $0.2$. The errors decrease with refinement, and
the finer-mesh errors decay at rates consistent with $O(\tau^2)$,
$O(\tau^3)$, $O(\tau^4)$,
and $O(\tau^5)$ for Gauss2, Radau3, Gauss4, and Radau5, respectively,
along the coupled space--time path.

\paragraph{Example 2: Convergence of the predictor--corrector scheme}
We apply the predictor--corrector scheme \eqref{eq:pc-corrector} on the
same meshes and time grids. At each time step, Algorithm~\ref{alg:pc-predictor} starts
from the constant path. We take $N_p=r-1$, where $r$ is the classical order of the underlying RK method.

\begin{table}[!htbp]
\centering
\small
\setlength{\tabcolsep}{4pt}
\begin{tabular}{cc*{4}{cc}}
\toprule
\raisebox{-1.5ex}[0pt][0pt]{$h_\ell$} & \raisebox{-1.5ex}[0pt][0pt]{$\tau_\ell$} & \multicolumn{2}{c}{PC-Gauss2} & \multicolumn{2}{c}{PC-Radau3} & \multicolumn{2}{c}{PC-Gauss4} & \multicolumn{2}{c}{PC-Radau5}\\
\cmidrule(lr){3-4}\cmidrule(lr){5-6}\cmidrule(lr){7-8}\cmidrule(lr){9-10}
& & $e$ & $p_\tau$ & $e$ & $p_\tau$ & $e$ & $p_\tau$ & $e$ & $p_\tau$\\
\midrule
\multicolumn{10}{c}{$T=0.1$}\\
\midrule
$h_0$ & $\tau_0$ & $2.074\mathrm{e}{-1}$ & --- & $2.137\mathrm{e}{-1}$ & --- & $2.125\mathrm{e}{-1}$ & --- & $2.127\mathrm{e}{-1}$ & ---\\
$h_0/2^{1}$ & $\tau_0/2^{2/r}$ & $8.915\mathrm{e}{-2}$ & 1.22 & $8.954\mathrm{e}{-2}$ & 1.88 & $8.942\mathrm{e}{-2}$ & 2.50 & $8.938\mathrm{e}{-2}$ & 3.13\\
$h_0/2^{2}$ & $\tau_0/2^{4/r}$ & $2.507\mathrm{e}{-2}$ & 1.83 & $2.560\mathrm{e}{-2}$ & 2.71 & $2.601\mathrm{e}{-2}$ & 3.56 & $2.575\mathrm{e}{-2}$ & 4.49\\
$h_0/2^{3}$ & $\tau_0/2^{6/r}$ & $6.428\mathrm{e}{-3}$ & 1.96 & $6.693\mathrm{e}{-3}$ & 2.90 & $6.907\mathrm{e}{-3}$ & 3.83 & $6.838\mathrm{e}{-3}$ & 4.78\\
$h_0/2^{4}$ & $\tau_0/2^{8/r}$ & $1.575\mathrm{e}{-3}$ & 2.03 & $1.654\mathrm{e}{-3}$ & 3.02 & $1.707\mathrm{e}{-3}$ & 4.03 & $1.730\mathrm{e}{-3}$ & 4.96\\
$h_0/2^{5}$ & $\tau_0/2^{10/r}$ & $3.656\mathrm{e}{-4}$ & 2.11 & $3.797\mathrm{e}{-4}$ & 3.19 & $3.928\mathrm{e}{-4}$ & 4.24 & $4.139\mathrm{e}{-4}$ & 5.16\\
\midrule
\multicolumn{10}{c}{$T=0.2$}\\
\midrule
$h_0$ & $\tau_0$ & $2.071\mathrm{e}{-1}$ & --- & $2.134\mathrm{e}{-1}$ & --- & $2.122\mathrm{e}{-1}$ & --- & $2.124\mathrm{e}{-1}$ & ---\\
$h_0/2^{1}$ & $\tau_0/2^{2/r}$ & $8.752\mathrm{e}{-2}$ & 1.24 & $8.799\mathrm{e}{-2}$ & 1.92 & $8.853\mathrm{e}{-2}$ & 2.52 & $8.811\mathrm{e}{-2}$ & 3.17\\
$h_0/2^{2}$ & $\tau_0/2^{4/r}$ & $2.425\mathrm{e}{-2}$ & 1.85 & $2.489\mathrm{e}{-2}$ & 2.73 & $2.519\mathrm{e}{-2}$ & 3.63 & $2.511\mathrm{e}{-2}$ & 4.53\\
$h_0/2^{3}$ & $\tau_0/2^{6/r}$ & $6.229\mathrm{e}{-3}$ & 1.96 & $6.472\mathrm{e}{-3}$ & 2.91 & $6.598\mathrm{e}{-3}$ & 3.87 & $6.589\mathrm{e}{-3}$ & 4.82\\
$h_0/2^{4}$ & $\tau_0/2^{8/r}$ & $1.525\mathrm{e}{-3}$ & 2.03 & $1.599\mathrm{e}{-3}$ & 3.03 & $1.641\mathrm{e}{-3}$ & 4.02 & $1.659\mathrm{e}{-3}$ & 4.98\\
$h_0/2^{5}$ & $\tau_0/2^{10/r}$ & $3.564\mathrm{e}{-4}$ & 2.10 & $3.756\mathrm{e}{-4}$ & 3.13 & $3.943\mathrm{e}{-4}$ & 4.11 & $4.075\mathrm{e}{-4}$ & 5.06\\
\bottomrule
\end{tabular}
\caption{Errors $e$ and observed orders $p_\tau$ for the predictor--corrector scheme \eqref{eq:pc-corrector} under \eqref{eq:time-refinement}. With $N_{\mathrm p}=r-1$, the expected rate is $O(\tau^r)$, where $r=2,3,4,5$ for PC-Gauss2, PC-Radau3, PC-Gauss4, and PC-Radau5, respectively.}
\label{tab:pc-matched-convergence}
\end{table}

Table~\ref{tab:pc-matched-convergence} shows errors and observed rates
close to those of the nonlinear methods in
Table~\ref{tab:p1-time-convergence}. The expected $O(\tau^r)$ rates
are recovered with $r$ linear solves per time step.

\paragraph{Example 3: Effect of the prediction count}
We vary $N_{\mathrm p}=1,\ldots,r-1$ for PC-Radau3, PC-Gauss4, and
PC-Radau5, using the same spatial meshes as in Examples 1 and 2. To examine
the formal rate $O(\tau^{N_{\mathrm p}+1})$ from
Remark~\ref{rmk:pc-expected-order}, we balance $O(\tau^{N_{\mathrm p}+1})$ with the $O(h^2)$
spatial error by taking
\begin{equation}\label{eq:pc-refinement}
 \tau_\ell=\tau_0\left(\frac{h_\ell}{h_0}\right)^{2/(N_{\mathrm p}+1)},
 \qquad \tau_0=0.01,\quad \ell=0,\ldots,6.
\end{equation}
For example, for PC-Radau3, this gives $\tau_\ell=\tau_0(h_\ell/h_0)$ when
$N_{\mathrm p}=1$ and $\tau_\ell=\tau_0(h_\ell/h_0)^{2/3}$ when
$N_{\mathrm p}=2$ to test the expected second order and third order convergence respectively.
\begin{figure}[h]
\centering
\includegraphics[width=0.98\textwidth]{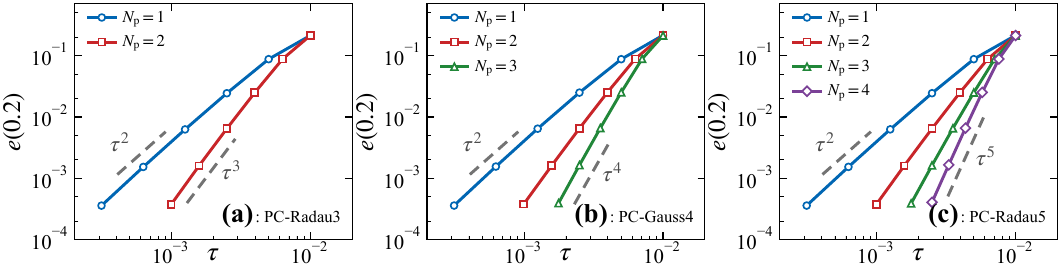}
\caption{Successive-refinement errors at $T=0.2$ for different
prediction counts $N_{\mathrm p}$ under \eqref{eq:pc-refinement}:
(a) PC-Radau3; (b) PC-Gauss4; (c) PC-Radau5.}
\label{fig:pc-prediction-counts}
\end{figure}

Figure~\ref{fig:pc-prediction-counts} plots $e(0.2)$ against
$\tau_\ell$. In each panel, the errors decrease as the mesh and time
step are refined. For PC-Radau3 in panel (a), the observed slope on
the finer meshes increases from about $2$ to $3$ as $N_{\mathrm p}$
increases from $1$ to $2$. Panels (b) and (c) show slopes progressing
from about $2$ to $4$ and $5$, respectively, with each additional
predictor step increasing the slope by approximately one. This agrees
with the formal argument in
Remark~\ref{rmk:pc-expected-order}. At $N_{\mathrm p}=r-1$, the
observed rates match those of the underlying RK methods. These rates
are measured along coupled refinement paths that depend on
$N_{\mathrm p}$.

\subsection{Structure preservation and \texorpdfstring{$L$}{L}-stability}
\label{sec:structure-tests}

\begin{figure}[!htbp]
\centering
\includegraphics[width=\textwidth]{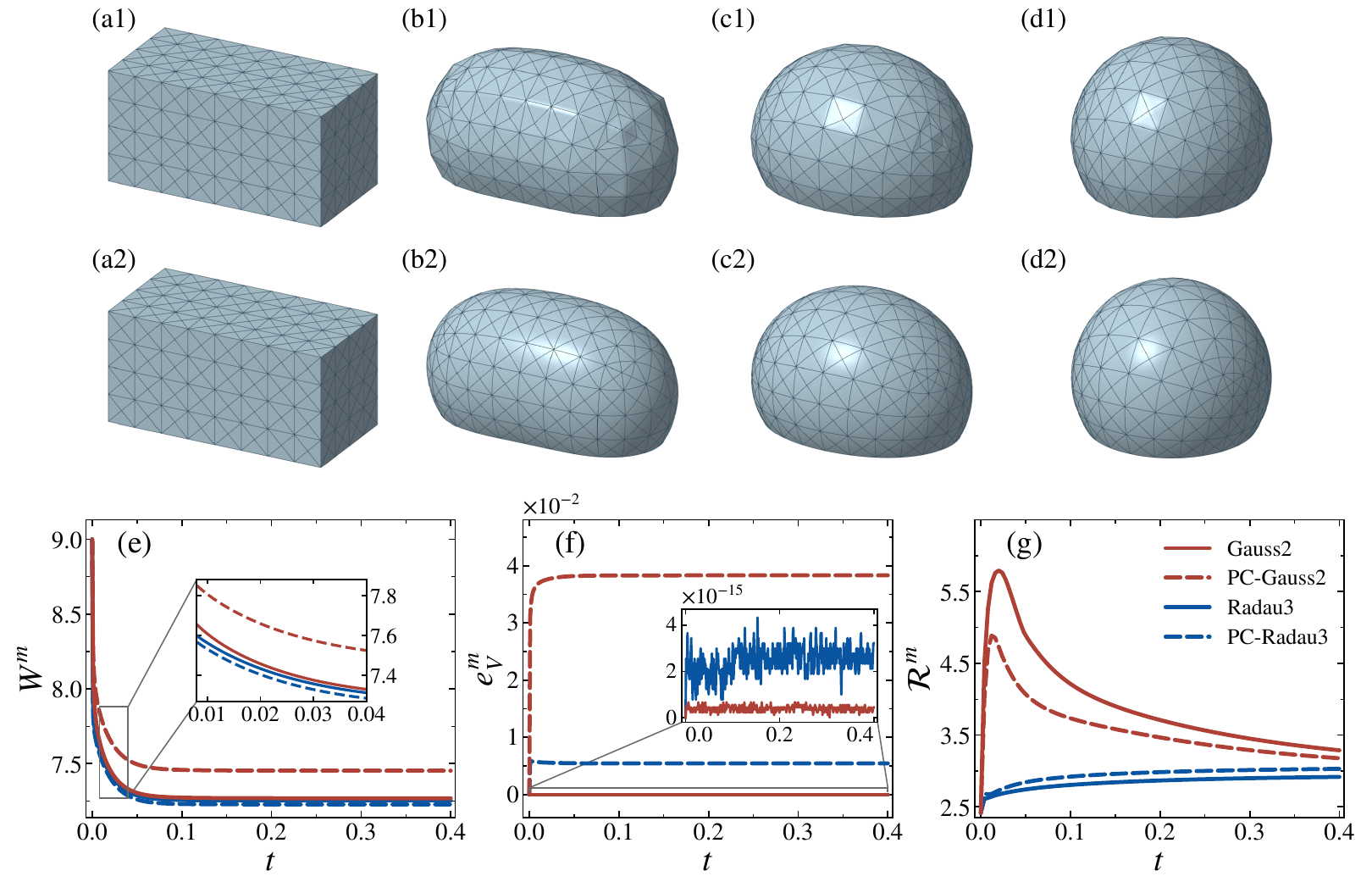}
\caption{Evolution of a $2\times1\times1$ cuboid. The upper and 
lower rows show the surfaces computed with Gauss2 and Radau3, respectively. 
From left to right, the columns correspond to $t=0$, $0.008$, $0.04$, and $0.4$. 
Panels (e)--(g) compare the discrete energy, relative volume error, and mesh ratio, respectively, for all four schemes.}
\label{fig:cuboid-structure}
\end{figure}

\paragraph{Example 4: Energy, volume, and mesh quality}
We consider the evolution of a $2\times1\times1$ cuboid on the
substrate, with an initial mesh of $512$ triangles and a time step
$\tau=10^{-3}$. Fig.~\ref{fig:cuboid-structure} presents the results
up to $T=0.4$, obtained by Gauss2 and PC-Gauss2 with $\mathbb P^1$
elements, and by Radau3 and PC-Radau3 with $\mathbb P^2$ elements.
For the predictor--corrector methods, we take $N_{\mathrm p}=1$ for PC-Gauss2  and
$N_{\mathrm p}=2$ for PC-Radau3, respectively. We solve the nonlinear Gauss2 and Radau3 systems by Newton’s method.

As shown in Fig.~\ref{fig:cuboid-structure}(e), the discrete energy
decreases for all four methods. The structure-preserving Gauss2 and
Radau3 schemes approach nearly the same final energy and conserve
volume to roundoff; see Fig.~\ref{fig:cuboid-structure}(e)(f). At
$T=0.4$, the relative volume errors are $3.83\times10^{-2}$ for
PC-Gauss2 and $5.46\times10^{-3}$ for PC-Radau3. The larger volume
drift of PC-Gauss2 is accompanied by a higher final energy. Moreover,
Fig.~\ref{fig:cuboid-structure}(g) shows that the mesh ratios remain
moderate throughout the evolution for all four methods.

\begin{figure}[!htbp]
\centering
\includegraphics[width=0.9\textwidth]{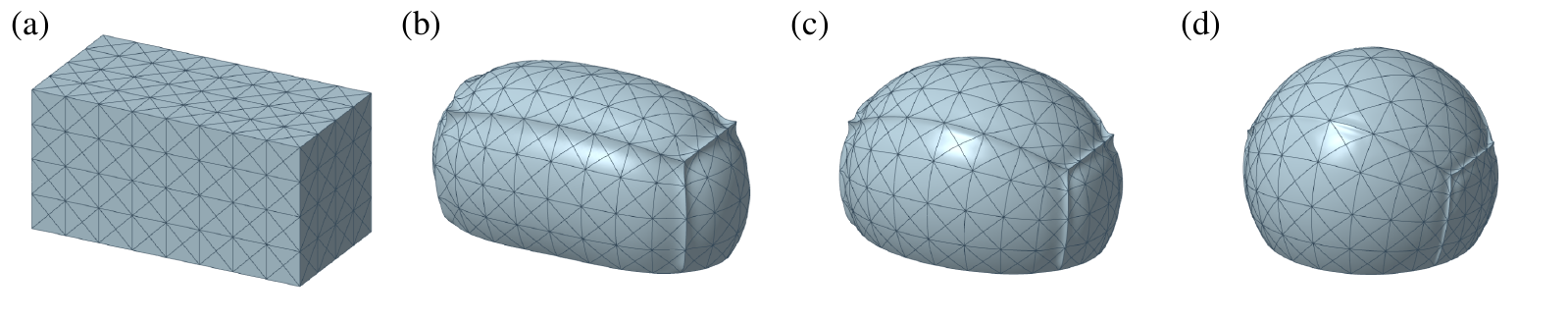}
\caption{Evolution of a $2\times1\times1$ cuboid by Gauss4. (a)--(d) 
show the snapshots at $t=0$, $0.008$, $0.04$, and $0.4$, respectively.}
\label{fig:cuboid-gauss4}
\end{figure}

\paragraph{Example 5: Mesh oscillations in the Gauss4 computation}
Gauss--Legendre methods are not $L$-stable, whereas Radau IIA methods
are $L$-stable and can damp stiff modes effectively
\cite{HairerWanner1996}. This property is particularly useful for
initial surfaces with sharp corners, such as the cuboid in Example~4.

We apply Gauss4 to the cuboid in Example 4 using $\mathbb P^3$ elements 
on 512 initial triangles and a time step of $\tau=10^{-3}$. We solve the
nonlinear system by Picard iteration. Local 
oscillations near the cornors remain visible in the surface mesh at $T=0.4$ (Fig. \ref{fig:cuboid-gauss4}), 
although the discrete energy decreases and the relative volume error remains 
below $1.8\times10^{-8}$. The Radau3 surface in Fig.~\ref{fig:cuboid-structure} appears smoother 
at the same time. This observation is consistent with the stronger damping of stiff 
modes by the underlying Radau IIA method, although the two computations also differ 
in spatial degree $ \mathbb P^3$ for Gauss4 and $ \mathbb P^2$ for Radau3.
Thus, We use Radau3 and PC-Radau3 in the remaining evolution tests.

\subsection{Evolution of non-spherical films}
\begin{figure}[htbp]
\centering
\includegraphics[width=\textwidth]{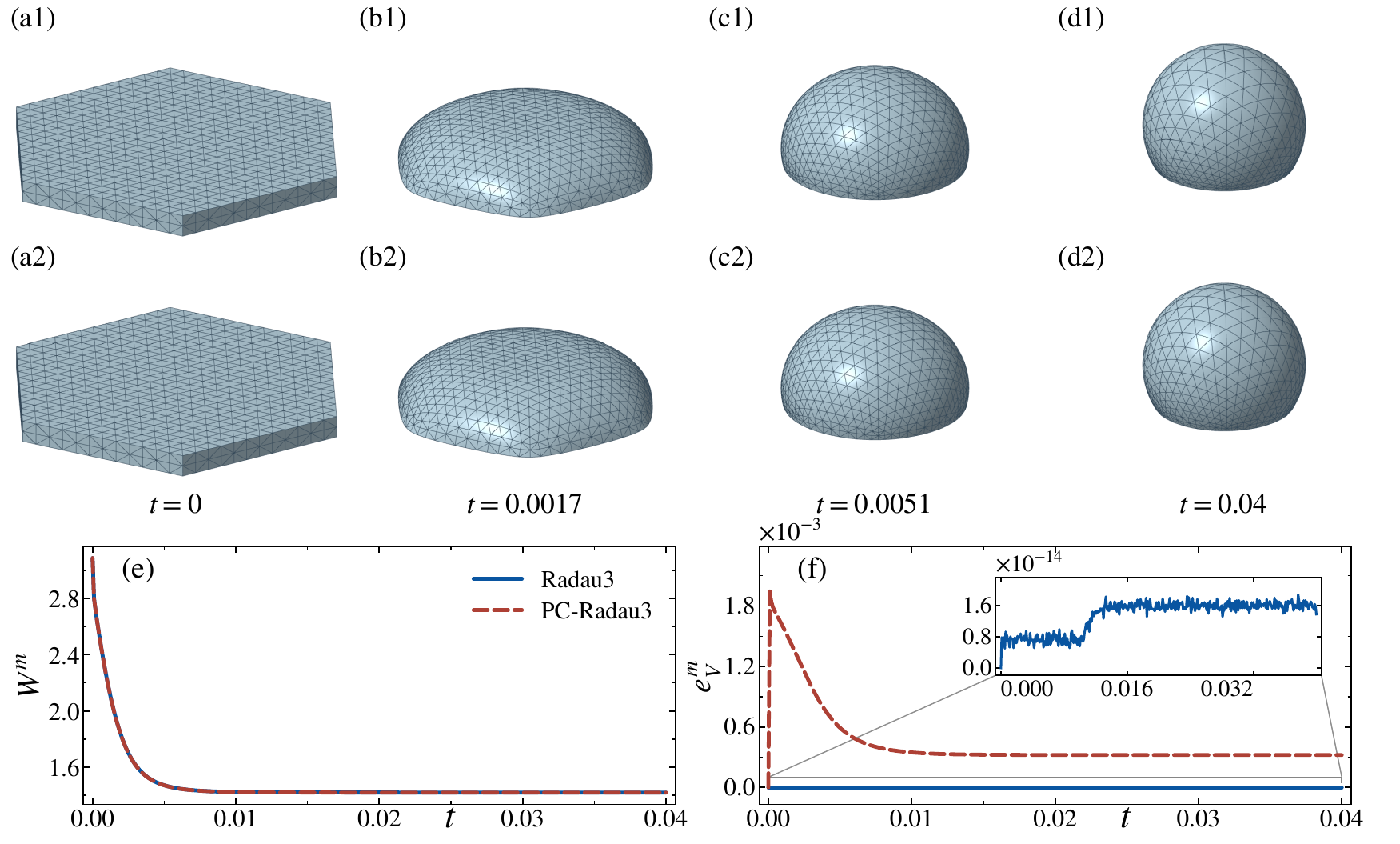}
\caption{Evolution of the hexagonal film computed by Radau3 (top row) and
PC-Radau3 (bottom row): (a)--(d) snapshots at the indicated times; (e) discrete energy $W^m$;
(f) relative volume error $e_V^m$.}
\label{fig:hexagon}
\end{figure}
\label{sec:evolution-examples}
For each initial shape, we use $P_2$ elements for both Radau3 and PC-Radau3. For PC-Radau3, we use two Picard predictor iterations per time step.
 Unless otherwise stated, we set $\theta_Y=120^\circ$ and $\eta=100$ and use the built-in Newton solver for nonlinear scheme.

\paragraph{Example 6: Evolution of a hexagonal film}
We consider a regular hexagonal plate of side length $\sqrt{2/3}$
and thickness $0.1$. The initial mesh has $1152$ triangles, and the
time step is $\tau=10^{-4}$. As shown in Fig.~\ref{fig:hexagon}, the 
hexagonal plate rounds and gradually approaches a cap-shaped profile. Both methods dissipate energy,
while Radau3 conserves volume to roundoff. At $t=0.04$, the relative
volume errors are below $1.7\times10^{-14}$ for Radau3 and
$2\times10^{-3}$ for PC-Radau3.

\begin{figure}[htbp]
\centering
\includegraphics[width=\textwidth]{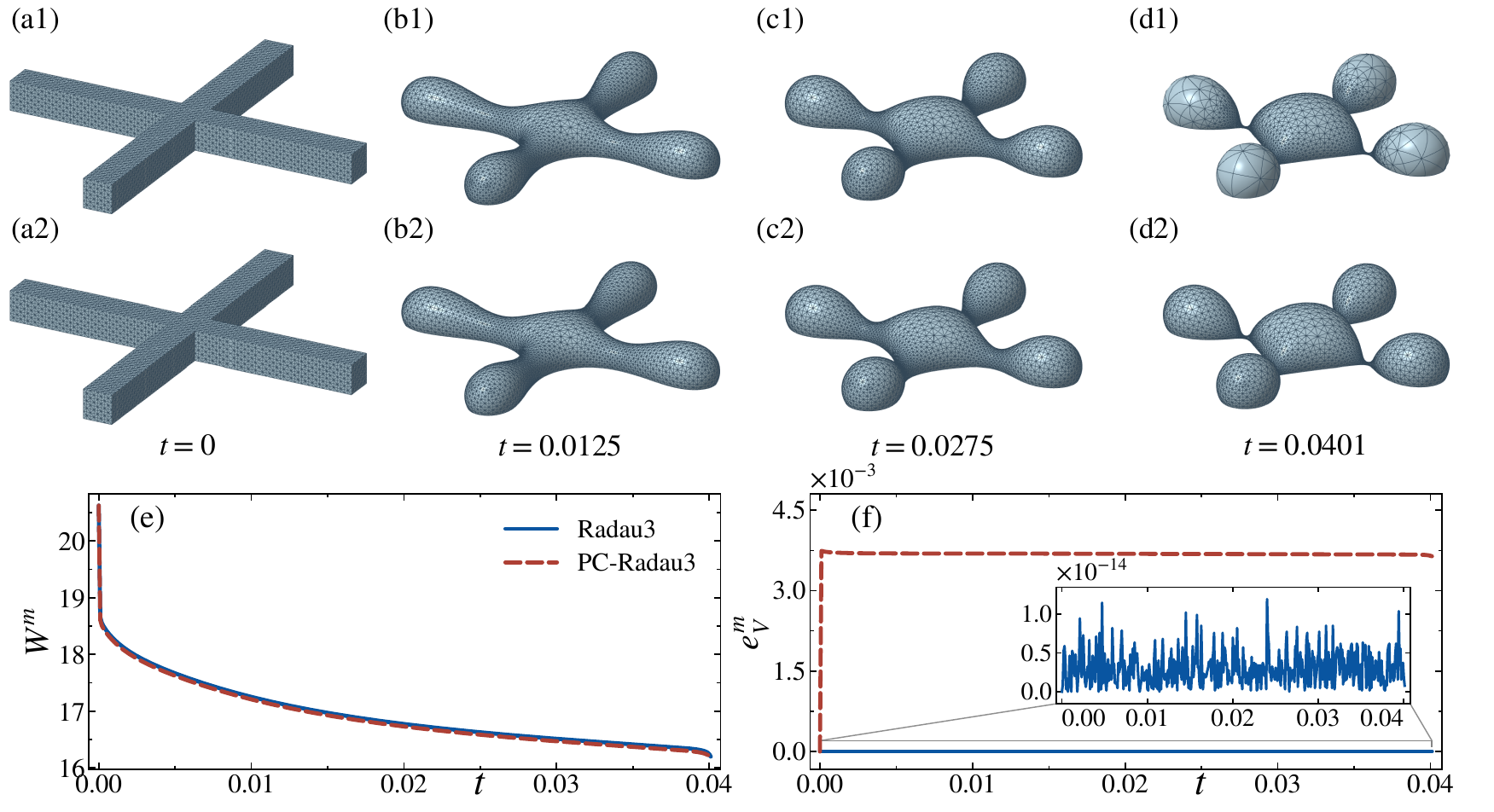}
\caption{Evolution of the four-arm cross computed by Radau3 (top row)
and PC-Radau3 (bottom row): (a)--(d) snapshots at the indicated times; (e) discrete energy $W^m$;
(f) relative volume error $e_V^m$.}
\label{fig:cross4}
\end{figure}

\paragraph{Example 7: Evolution of a four-arm cross}
We consider a four-arm cross of thickness $0.5$, with each arm of
width $0.5$ and length $2.75$. We set $\eta=800$, use an initial
mesh of $9088$ triangles, and take $\tau=10^{-4}$. As shown in Fig.~\ref{fig:cross4}, 
The sharp edges and corners round off early in the evolution, and a lobe forms at the 
tip of each arm. The necks connecting the lobes to the center of the film then narrow as the film approaches pinch-off. Moreover,
 from Fig.~\ref{fig:cross4}(e) and (f), both methods dissipate energy, while Radau3
conserves volume to roundoff. At $t=0.04$, the relative volume
errors are below $1.2\times10^{-14}$ for Radau3 and
$3.6\times10^{-3}$ for PC-Radau3.

\begin{figure}[htbp]
\centering
\includegraphics[width=\textwidth]{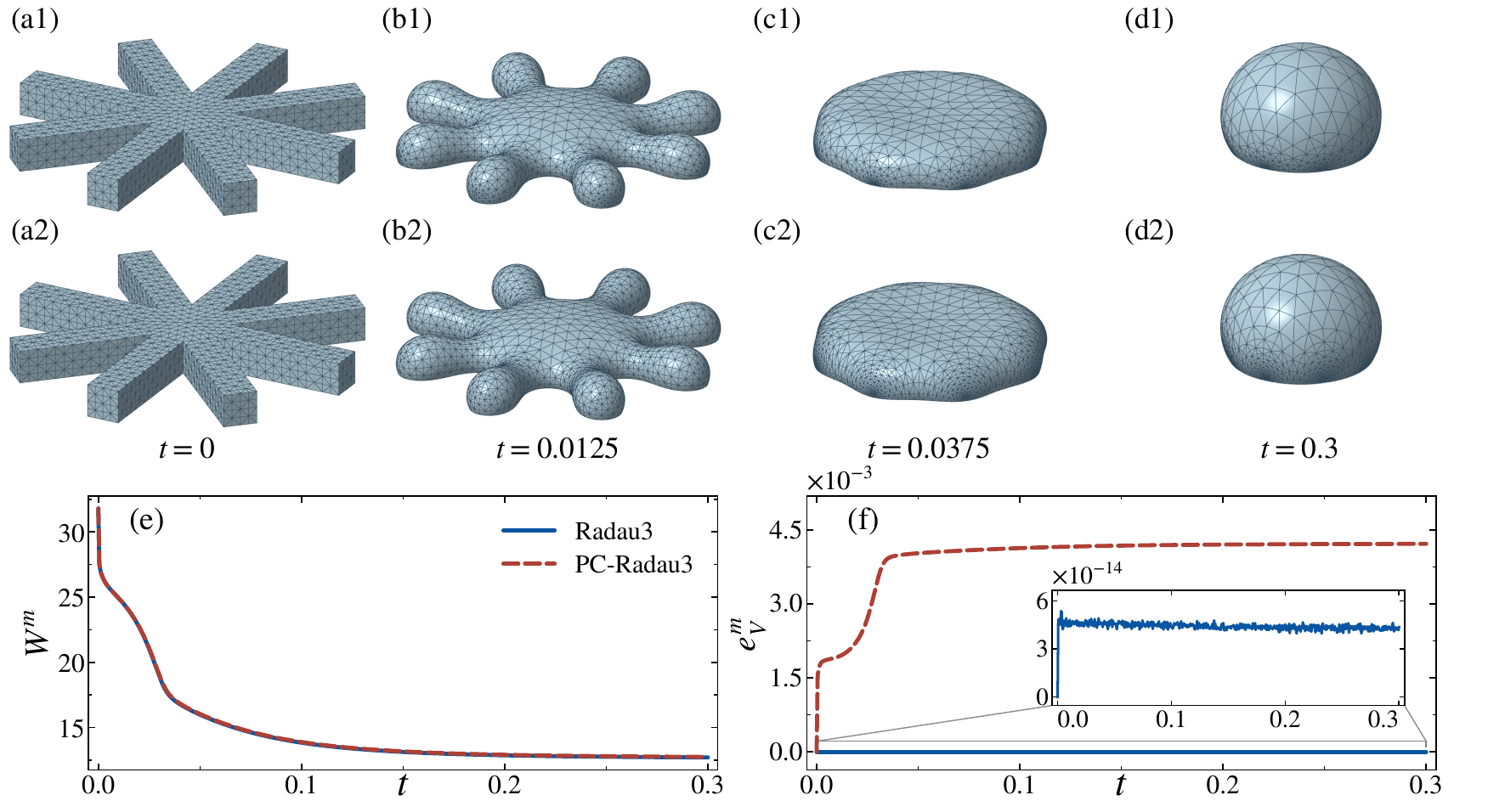}
\caption{Evolution of the eight-arm film by Radau3 (top row) and
PC-Radau3 (bottom row): (a)--(d) snapshots at the indicated times;
(e) discrete energy $W^m$;
(f) relative volume error $e_V^m$.}
\label{fig:rice8}
\end{figure}
\paragraph{Example 8: Evolution of an eight-arm film}
The initial film has thickness $0.5$ and eight arms, each of width $0.5$ and length $2$. We set $\theta_Y=120^\circ$ and use $\mathbb P^2$
elements on $3264$ triangles with $\tau=5\times10^{-4}$.
As shown in Fig.~\ref{fig:rice8}, the sharp edges and corners first
become smooth, and the ends of the arms develop rounded lobes. The
lobes then retract toward the center, and the film gradually relaxes
toward a single cap. Fig. ~\ref{fig:rice8}(e) shows that both methods dissipate energy.
 From Fig.~\ref{fig:rice8}(f), the
Radau3 relative volume error remains below $5.4\times10^{-14}$, while
the PC-Radau3 error is $4.22\times10^{-3}$ at $t=0.3$.

\paragraph{Example 9: Evolution of a square ring}
The initial film is a square ring with outer side length $7$, inner side length $6$, and thickness $0.5$.
The initial mesh has $4752$ triangles, and the time step is
$\tau=5\times10^{-4}$. The initial film surface has annular topology.
Theorem~\ref{prop:disk-equivalence} establishes equivalence with the
sharp-interface model for surfaces of disk topology, so the annular
case requires a separate analysis. Here we apply the proposed schemes
to examine their numerical behavior for a film with a hole.

\begin{figure}[htbp]
\centering
\includegraphics[width=\textwidth]{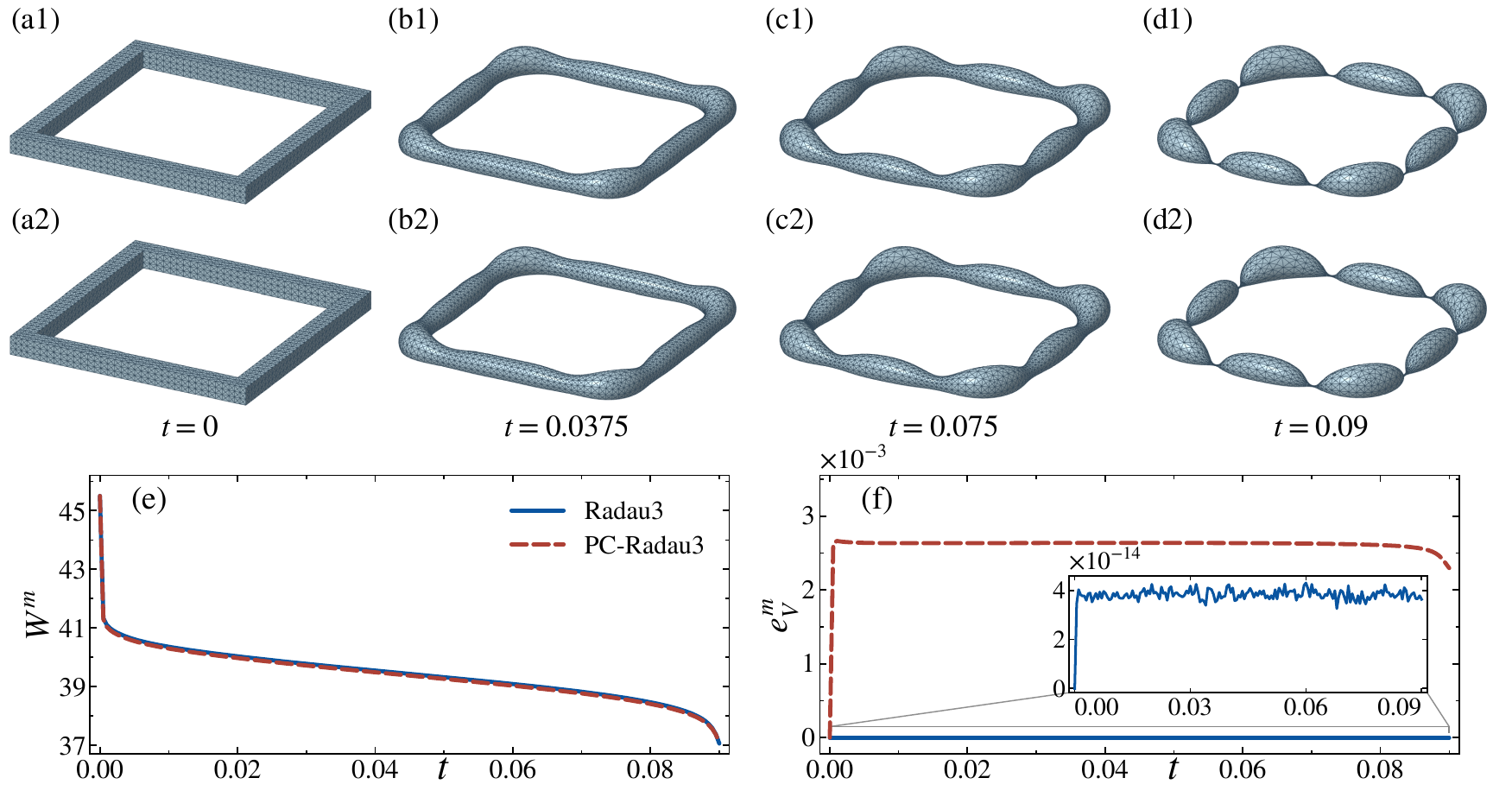}
\caption{Evolution of the square-ring  by Radau3 (top row) and PC-Radau3
(bottom row). (a)--(d)  snapshots at the indicated times; (e) discrete energy $W^m$;
(f) relative volume error $e_V^m$.}
\label{fig:long-ring}
\end{figure}

Figure~\ref{fig:long-ring} shows that the initially sharp corners
and edges quickly become smooth. As the evolution proceeds, eight
lobes develop along the ring and the necks between them gradually
narrow. Both methods dissipate energy, while Radau3 preserves the
volume to numerical precision. These results indicate that the proposed schemes can also be applied
to surfaces with nontrivial topology. However, the equivalence between
the conformal pullback system and the original sharp-interface model
has not been established for such surfaces. Consequently, the
high-order accuracy of the schemes for the original model is not
guaranteed in this setting.

\subsection{Island-number phase diagram}
\label{sec:island-phase}

Finally, we investigate the dewetting of an initially rectangular film with
dimensions $L\times1\times1$. Depending on the initial length and
Young angle, the film may relax toward a single island or develop
necks that lead to multiple islands. Following \cite{ZJB2020}, we
examine how the resulting morphology depends on $L$ and $\theta_Y$.
We use Radau3 and PC-Radau3 with $\mathbb P^2$ elements, taking
$\theta_Y\in\{50^\circ,60^\circ,70^\circ,80^\circ,90^\circ,
105^\circ,120^\circ,150^\circ\}$ and integer lengths $1\le L\le26$.

\begin{figure}[htbp]
\centering
\includegraphics[width=\textwidth]{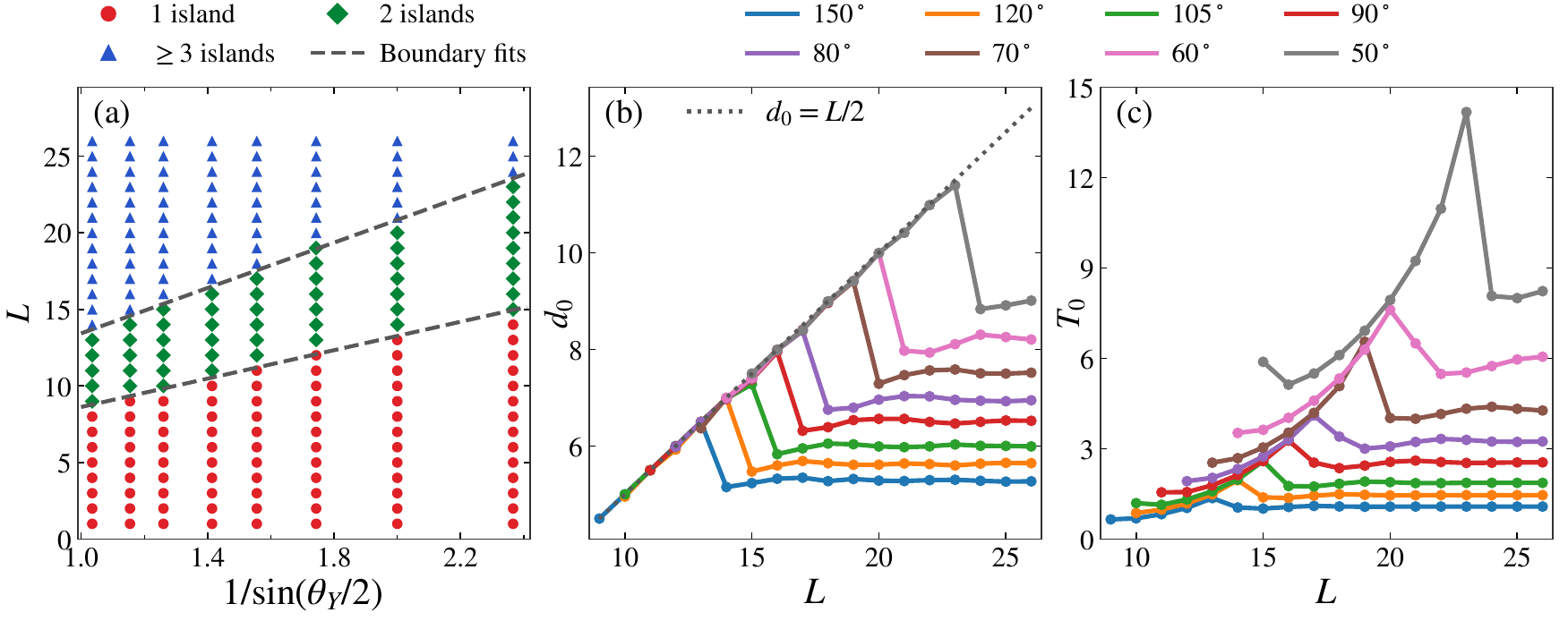}
\caption{Dewetting of $L\times1\times1$ rectangular films:
(a) observed island-number classes versus $1/\sin(\theta_Y/2)$ and
$L$, with dashed lines denoting linear fits to the class boundaries;
(b) distance $d_0$ from the first pinch-off location to the
nearer end of the initial film; (c) estimated first pinch-off time
$T_0$. The results in (b) and (c) are obtained by PC-Radau3.}
\label{fig:island-phase-pinch}
\end{figure}

Figure~\ref{fig:island-phase-pinch}(a) shows the observed
island-number classes in the $(1/\sin(\theta_Y/2),L)$ plane.
The dashed lines are linear fits to the boundaries between 
the one-island, two-island, and three-or-more-island regimes. For a fixed
Young angle, longer films tend to form more islands. Radau3 and
PC-Radau3 give the same classification throughout this parameter
sweep, and most results agree with those reported in \cite{ZJB2020}.

To characterize the first pinch-off, we record its position and time
using PC-Radau3. We take the center of the initial film as the origin
and denote by $x_p\in[-L/2,L/2]$ the longitudinal coordinate of the
first pinch-off location. The distance from the first pinch-off location to 
the nearer end of the initial film is
\begin{equation}
 d_0=\frac L2-|x_p|.
\end{equation}
And We denote the estimated first pinch-off time by $T_0$.

Figure~\ref{fig:island-phase-pinch}(b) shows $d_0$ as a function
of $L$. In the two-island regime, the first neck forms at the center
of the symmetric film, giving $d_0=L/2$, as indicated by the dotted
line. As the initial length $L$ increases, the first pinch-off occurs 
farther from the center of the film. At each Young angle, $d_0$ varies 
little over the largest lengths sampled. Fig.~\ref{fig:island-phase-pinch}(c) shows a similar dependence on $L$ for the first pinch-off time $T_0$.

\section{Conclusions}\label{sec:conclusion}

We have developed arbitrarily high-order parametric finite element
methods for three-dimensional solid-state dewetting on a flat
substrate. Using a conformal local pullback, we reformulated the sharp-interface
model on a fixed reference surface. For smooth surfaces of disk topology,
the resulting system enforces conformality and recovers the original
model. We then derived a conformal weak formulation and discretized it using Runge--Kutta
collocation methods and averaged normal--Jacobian vectors. The
resulting scheme preserves volume and dissipates energy for
algebraically stable methods. We also constructed an energy-stable
predictor--corrector scheme and established the well-posedness of its
linear systems. Numerical experiments were presented to illustrate
the performance of the proposed schemes.

\section*{Acknowledgements}
The author thanks Professor Weizhu Bao for helpful discussions on this work.

\appendix
\renewcommand{\thetheorem}{\Alph{section}.\arabic{theorem}}

\section{Properties of algebraically stable collocation methods}
\label{app:rk-properties}

\begin{lemma}[Properties of algebraically stable collocation methods]
\label{lem:rk-average-relation}
Consider an algebraically stable collocation method \eqref{eq:RK-coeff}
with $0\le c_1<\cdots<c_q\le1$. Then $b_i>0$ for every $i$, and the
following properties hold.
\begin{enumerate}[label=(\roman*),leftmargin=2.3em,
                  itemsep=0.3\baselineskip,topsep=0.3\baselineskip]
\item The averaged coefficients in \eqref{eq:boundary-symplectic-average}
satisfy, for $i,j=1,\ldots,q$,
\begin{align}
 b_i\widehat a_{ij}+b_j\widehat a_{ji}&=b_i b_j,
 \label{eq:average-symplectic-coefficients}\\
 2b_i(a_{ij}-\widehat a_{ij})&=\mathsf M_{ij}.
 \label{eq:pc-collocation-average-difference}
\end{align}
\item The method is diagonally stable in the sense of
\cite{HundsdorferSchneid1990}: there is a positive diagonal matrix
$\mathsf D$ such that
\begin{equation}\label{eq:collocation-diagonal-stability}
 \mathsf D\mathsf A+\mathsf A^T\mathsf D\succ0.
\end{equation}
\end{enumerate}
\end{lemma}
\begin{proof}
By \cite[Corollary~IV.13.10]{HairerWanner1996}, the method has order at
least $2q-1$, so its quadrature is exact through degree $2q-2$. Applying
this quadrature to $\ell_i^2$ gives
$0<\int_0^1\ell_i(\theta)^2\dt\theta
 =\sum_{j} b_j\ell_i(c_j)^2=b_i.$

For~(i), set $P_i(\theta)=\int_0^\theta\ell_i(r)\dt r$, so that
$P_i(1)=b_i$ and $P_j(c_i)=a_{ij}$. Integration by parts gives
\begin{equation}\label{eq:sym1}
 b_i\widehat a_{ij}+b_j\widehat a_{ji}
 =\int_0^1(P_iP_j)'\dt\theta=b_i b_j.
\end{equation}
The leading terms in $\ell_iP_j-\ell_jP_i$ cancel, so this
polynomial has degree at most $2q-2$. Quadrature exactness gives
\begin{equation}\label{eq:sym2}
 b_i\widehat a_{ij}-b_j\widehat a_{ji}
 =\int_0^1(\ell_iP_j-\ell_jP_i)\dt\theta
 =b_i a_{ij}-b_j a_{ji}.
\end{equation}
Combining \eqref{eq:sym1} and \eqref{eq:sym2}  and \eqref{eq:rk-stability-matrix}
proves \eqref{eq:pc-collocation-average-difference}.

For~(ii), if $c_i=0$, then $a_{ii}=0$ and
$\mathsf M_{ii}=-b_i^2<0$, a contradiction. Thus $c_i>0$ for all $i$.
Choose $\mathsf D=\operatorname{diag}(b_i/c_i)_{i=1}^q$. For
$\boldsymbol z\ne\boldsymbol0$, set
$u(\theta)=\sum_j z_jP_j(\theta)=\theta v(\theta)$, where
$v\in\mathcal P_{q-1}([0,1])$. Then $u'(c_i)=z_i$ and
$u(c_i)=(\mathsf A\boldsymbol z)_i$. Since $v^2+\theta vv'$ has degree
at most $2q-2$, quadrature exactness and integration by parts give
\[
 \boldsymbol z^T(\mathsf D\mathsf A+\mathsf A^T\mathsf D)\boldsymbol z
 =2\sum_i\frac{b_i}{c_i}u'(c_i)u(c_i)
 =2\int_0^1(v^2+\theta vv')\dt\theta
 =\int_0^1v^2\dt\theta+v(1)^2>0.
\]
The last inequality holds because $\boldsymbol z\ne\boldsymbol0$
implies $v\not\equiv0$.
\end{proof}


\section{Well-posedness of Bao-Zhao scheme}
\label{app:bao-zhao-solvability}

Let $S^m$ be a connected polyhedral surface, and use the spaces
$\mathbb V^m$ and $\mathbb X^m$ in \eqref{eq:fe-spaces} with $k=1$.
The mass-lumped product $(\cdot,\cdot)_{S^m}^h$ is defined in
\cite[Eq.~(3.5)]{BZ2023}; all other integrals below are exact. In our
notation, the boundary vectors in \cite[Eqs.~(3.4) and~(3.7)]{BZ2023} are
\begin{equation}\label{eq:bz-boundary-vectors}
 \Nvec_\Gamma^m:=\Nvec_\Gamma^h(\X_\Gamma^m),
 \qquad
 \Nvec_\Gamma^{m+\frac12}
 :=\frac12\bigl[\Nvec_\Gamma^m
                  +\Nvec_\Gamma^h(\X_\Gamma^{m+1})\bigr].
\end{equation}
These correspond to $\boldsymbol n_\Gamma^m$ and
$\boldsymbol n_\Gamma^{m+\frac12}$ in~\cite{BZ2023}, respectively;
$\Nvec_\Gamma^m$ is the outward unit normal on each boundary edge.
The scheme \cite[Eq.~(3.6)]{BZ2023} reads: given $\X^m=\Id_{S^m}$, find
$(\X^{m+1},\mathcal H^{m+1})\in\mathbb X^m\times\mathbb V^m$
such that
\begin{subequations}\label{eq:bz-scheme}
\begin{align}
 &\left(\frac{\X^{m+1}-\X^m}{\tau}\cdot\nvec^m,
        \phi^h\right)_{S^m}^h
 +(\mgrad\mathcal H^{m+1},\mgrad\phi^h)_{S^m}=0,
 \label{eq:bz-scheme-1}\\
 &(\mathcal H^{m+1}\nvec^m,\boldsymbol w_i^h)_{S^m}^h
 =(\mgrad\X^{m+1},\mgrad\boldsymbol w_i^h)_{S^m}
 -\sigma(\Nvec_\Gamma^{m+\frac12},\boldsymbol w_i^h)_{\Gamma^m}
 +\frac1{\eta\tau}\bigl(
       (\X_\Gamma^{m+1}-\X_\Gamma^m)\cdot\Nvec_\Gamma^m,
       \boldsymbol w_i^h\cdot\Nvec_\Gamma^m\bigr)_{\Gamma^m}.
 \label{eq:bz-scheme-2}
\end{align}
\end{subequations}
for all $\phi^h\in\mathbb V^m$ and
$\boldsymbol w_i^h\in\mathbb X^m$.

\begin{theorem}[Well-posedness]\label{thm:bz-solvability}
Under assumptions (i)--(iii) of \cite[Theorem~3.1]{BZ2023},
\eqref{eq:bz-scheme} has a unique solution for every
$\sigma\in(-1,1)$, $\eta>0$ and $\tau>0$.
\end{theorem}
\begin{proof}
Let $(\boldsymbol\xi,\chi)\in\mathbb X^m\times\mathbb V^m$ solve the
homogeneous system. By linearity of $\Nvec_\Gamma^h$, the homogeneous
part of $\Nvec_\Gamma^{m+\frac12}$ is
$\frac12\Nvec_\Gamma^h(\boldsymbol\xi_\Gamma)$. Testing the two
equations with $\tau\chi$ and $-\boldsymbol\xi$, respectively, and
using \eqref{eq:appendix-boundary-bound} gives
\begin{equation}
\begin{aligned}[b]
 0={}&\tau\|\mgrad\chi\|_{S^m}^2
       +\|\mgrad\boldsymbol\xi\|_{S^m}^2
       -\frac\sigma2
        (\Nvec_\Gamma^h(\boldsymbol\xi_\Gamma),
                         \boldsymbol\xi_\Gamma)_{\Gamma^m}
       +\frac1{\eta\tau}
         \|\boldsymbol\xi_\Gamma\cdot\Nvec_\Gamma^m\|_{\Gamma^m}^2\\
 \ge{}&\tau\|\mgrad\chi\|_{S^m}^2
       +\left(1-\frac{|\sigma|}{2}\right)
                         \|\mgrad\boldsymbol\xi\|_{S^m}^2
       +\frac1{\eta\tau}
         \|\boldsymbol\xi_\Gamma\cdot\Nvec_\Gamma^m\|_{\Gamma^m}^2
 \ge0.
\end{aligned}
\label{eq:bz-coercivity}
\end{equation}
Hence $\mgrad\chi=0$, $\mgrad\boldsymbol\xi=\boldsymbol0$ and
$\boldsymbol\xi_\Gamma\cdot\Nvec_\Gamma^m=0$. By connectedness,
$\chi$ and $\boldsymbol\xi$ are constant, and
$\boldsymbol\xi\cdot\evec=0$. Assumption~(ii) gives
$\boldsymbol\xi=\boldsymbol0$, and assumption~(iii) then gives
$\chi=0$, as in the proof of \cite[Theorem~3.1]{BZ2023}. The square
linear system is therefore uniquely solvable.
\end{proof}

\setlength{\bibsep}{2pt}

\end{document}